\documentclass[11pt,leqno]{article}
\usepackage[pdftex]{color,graphicx}

\usepackage{amsmath,amssymb,amsthm,epsf,epsfig}
\usepackage{euscript}
\usepackage{mathrsfs}
\usepackage[title]{appendix}%
\newtheorem{theorem}{Theorem}[section]

\newtheorem{remark}{\sc Remark}[section]

\newtheorem{assumption}{\sc Assumption}[section]

\newcommand{\vc}[1]{{\boldsymbol #1}}  

\newcommand{\vb}{\vc v}
\newcommand{\wb}{\vc w}
\newcommand{\ub}{\vc u}
\newcommand{\nb}{\vc n}

\newcommand{\Hb}{\vc H}
\newcommand{\fb}{\vc f}
\newcommand{\gb}{\vc g}

\begin{document}

\title{Convergence of the linearized Uzawa and Arrow-Hurwicz methods
for saddle point problems perturbed by a Navier-Stokes type operator}

\author{{\sc Lori Badea}\thanks{Institute of Mathematics of the
Romanian Academy, P.O. Box 15-764, 014700 Bucharest, Romania (e-mail: lori.badea@imar.ro)}
}
\date{}
\maketitle
\baselineskip=12.5pt

\begin{abstract}
In this paper, we define in general Hilbert spaces, a saddle point problem which is perturbed by a Navier-Stokes type operator. 
When the optimization inequalities of this problem are unconstrained and the problem is defined in Sobolev spaces, it becomes a generalization of a steady Navier-Stokes problem with non-homogeneous boundary conditions.
To solve the problem, we define Uzawa and Arrow-Hurwicz algorithms where the nonlinear operator is linearized. 
For both algorithms we give explicit convergence conditions depending on the problem data. 
Supposing that the inf-sup condition is not satisfied, we get, as in the classical results, that the sequence of the unknown corresponding to, say, the velocity
strongly converges and the sequence corresponding to the pressure weakly converges. Assuming that the inf-sup condition is satisfied, we get that both sequences strongly converge
and prove that after a certain number of iterations the convergence 
becomes geometrical and we write an explicit expression of the convergence rate as a function of the problem data.

To our knowledge, there is no systematic study, with numerical examples, of the Uzawa or Arrow-Hurwicz methods for the Navier-Stokes problem with non-homogeneous boundary conditions. 
To apply the general theory to the non-homogeneous Navier-Stokes problem, we first briefly introduce this problem and then present the numerical experiments carried out for
a two-dimensional problem of the fluid flow through a channel with a circular obstacle.
All the numerical results are in concordance with the theoretical predictions. 
We compare our numerical convergence results with results from the literature and formulate some comments arising from this comparison. 
Finally, we emphasize that although the results of this article concern problems with non-homogeneous boundary conditions, they remain valid for homogeneous boundary conditions with very few modifications.
\end{abstract}
\bigskip



\section{Introduction}
\label{sec1}
\setcounter{equation}{0}

The study of the Navier-Stokes problem is the object of an impressive number of papers in the literature.
There are books which are almost entirely devoted to this problem, \cite{cf}, \cite{gr}, \cite{rt77}, \cite{rt79} or \cite{rt83}.
Other books contain chapters dealing with various aspects of the problem. For instance, the time-dependent problem is approached from the point of view of nonlinear semigroups in \cite{vb}.
However, to the best of our knowledge, although the Uzawa and Arrow–Hurwicz methods (introduced for the first time in \cite{u58} and \cite{ah56}), or their variants, are among the main numerical methods used to solve the Stokes and Navier-Stokes problems, a systematic analysis of their convergence is lacking in the literature. 
Based on the finite element results in \cite{bs08} or in \cite{qv94}, 
convergence of these methods applied to a Navier-Stokes problem with homogeneous boundary conditions is analyzed in \cite{chs15} for the finite element variant of the Uzawa method, and in \cite{chs17}, for that of the Arrow-Hurwicz method.
As far as we know, these papers are the only ones to give explicit convergence rates
of these methods for a Navier-Stokes problem.
Also, following similar ideas, the convergence of the finite element variant of the Arrow-Hurwicz method for magneto-hydrodynamics flows has been studied in \cite{yjk19}, \cite{kh22} and \cite{xy25}. 

This paper is a continuation of \cite{lb23} and \cite{lb25}, where the convergence of the Uzawa and Arrow-Hurwicz algorithms as well as of their multigrid variants is analyzed by adopting the framework introduced in \cite{et}  for the definition of the saddle point problems, the saddle point being defined by optimizations on convex sets. Evidently,
the results obtained there are directly applicable to the Stokes problems. Now, we consider the same framework in this paper, but the saddle point problem is perturbed by 
a Navier-Stokes type operator. 
As in the previous case of the Stokes problem, in the new framework of this paper, a steady Navier-Stokes type problem is obtained when we use the Sobolev spaces and 
the optimization inequalities of the problem are unconstrained.
As we have pointed out in the Abstract, we mention that although the results of this paper concern problems with non-homogeneous boundary conditions, they remain valid for homogeneous boundary conditions with very few modifications.

To solve the perturbed saddle-point problem we define
Uzawa and Arrow-Hurwicz algorithms where the nonlinear operator is linearized. 
For both algorithms, we provide explicit convergence conditions that depend on the problem data.
When the inf-sup condition is not satisfied, we get, as in the classical results, that the sequence of the unknown corresponding to, say, the velocity strongly converges whereas the sequence corresponding to the pressure weakly converges. 
Assuming that the inf-sup condition is satisfied, we find that the two sequences
strongly converge. 
We prove that the convergence may not be
geometrical from the beginning of the iteration, but that from a
certain number of iterations, it becomes geometrical and we write
an explicit expression of the convergence rate as a function of the
problem data.

To apply the general theory to the non-homogeneous Navier-Stokes problem, we begin by briefly presenting this problem. 
Next, for the Uzawa and Arrow-Hurwicz methods, we give the numerical results obtained from numerical experiments carried out on a two-dimensional problem of the fluid flow in a channel containing a circular obstacle.
These results are presented in comparison with those obtained for the corresponding Stokes problem. 
In order to illustrate the convergence of the methods, we present tables giving the number of iterations depending on the viscosity and the values of the problem parameters. To illustrate the convergence rate of the methods, we plot the curve of the errors obtained at each iteration during a fixed experiment.
The numerical results agree very well with the theoretical predictions.

In our view, this paper is motivated by the fact that, by having explicit expressions for the convergence conditions and the convergence rates of the methods, we can further investigate the dependence of the convergence depending on the problem data or the relaxation parameters of the methods, possibly finding their optimal values.
Also, as we have already said, to our knowledge, the only papers providing a convergence rate for the Uzawa or Arrow-Hurwicz methods are \cite{chs15} and \cite{chs17} for the Navier-Stokes problem, and \cite{yjk19}, \cite{kh22} and \cite{xy25}, for magneto-hydrodynamics flow problems. In these papers, the analysis is made only for problems with homogeneous boundary conditions, the methods are considered in finite element variants and their starting approximation is taken as the solution of the corresponding Stokes problem, or a similar solution, in the case of magneto-hydrodynamic problems.
In our numerical experiments, the problem has non-homogeneous boundary conditions and 
the initial approximation of the Uzawa and Arrow-Hurwicz methods was zero. 
However, to compare the numerical results with those in the papers cited above, we plotted again the curve of errors obtained at each iteration during a fixed experiment but the methods having as a starting approximation the corresponding Stokes solution, as in the cited papers. 
The number of iterations required to reach a given error was not significantly different from that obtained with zero boundary conditions; furthermore, convergence only became geometric after a certain number of iterations. 
We can conclude that the methods have a geometric convergence rate throughout the iteration only if the problem has homogeneous boundary conditions.
 
The paper is organized as follows.
In the next section, we introduce the framework of the paper and define the general perturbed saddle point problem we are dealing with. In Section 3, we define and prove the convergence of a linearized Uzawa algorithm for the introduced problem. Section 4 is devoted to the linearized Arrow-Hurwicz algorithm where, as for Uzawa algorithm, we define it and prove a convergence theorem. 
In Section 5, 
we give numerical results obtained for the Navier-Stokes problem with non-homogeneous boundary conditions presented above and make some comments regarding the convergence of the two analyzed methods, comparing it with other results from the literature.
In Section 6, we briefly present some conclusions.

Finally, we mention that, in order to have an easier overall view of the introduced algorithms and the results obtained in this paper, 
the two proofs of the convergence theorems have been moved to an appendix, given their length. The reader interested in these proofs is requested to find them in this section.

\section{Framework}
\label{sec2}
\setcounter{equation}{0}

Let $X$ and $M$ be two Hilbert spaces whose inner products and norms are denoted $(\cdot,\cdot)_X$, $||\cdot||_X$ and $(\cdot,\cdot)_M$, $||\cdot||_M$, and ${\cal X}\subseteq X$ and ${\cal M}\subseteq M$ are non-empty closed convex subsets of $X$ and $Y$, respectively.
We consider a G\^ateaux differentiable functional $F:{\cal X}\to {\bf R}$ and 
assume that there exist two constants
$\alpha,\;\beta>0$ for which
\begin{equation}\label{spineq}
\begin{array}{l}
\alpha||v-u||_X^{2}\le \langle F'(v)-F'(u),v-u\rangle 
\mbox{ and }\\
||F'(v)-F'(u)||_{X'} \le \beta||v-u||_X,
\end{array}
\end{equation}
for any $u,v\in {\cal X}$.
Furthermore, we consider $\Phi\mbox{ : }{\cal X}\to M'$, a Lipschitz function of ${\cal X}$ in $M'$, i.e., there exists $\gamma>0$ such that
\begin{equation}\label{lip}
\begin{array}{l}
||\Phi(v)-\Phi(w)||_{M'}\le \gamma ||v-w||_X\mbox{ for any }v,\,w\in {\cal X}
\end{array}
\end{equation}
The convergence results we prove relate to two cases depending on whether we assume that the inf-sup condition is satisfied or not. In these case, beside the Lipschitz condition (\ref{lip}), we ask some supplementary conditions:

\noindent
- when the inf-sup condition is not satisfied, beside the Lipschitz condition (\ref{lip}), we assume that ${\cal X}\ni v \mapsto \langle\Phi(v),q\rangle$ is convex and lower
semicontinuous for all $q\in {\cal M}$.

\noindent
- if we assume that the inf-sup condition is satisfied, i.e., there exists 
$\mu> 0$ such that
\begin{equation}\label{is}
\begin{array}{l}
\inf_{q\in{\cal  M}}\sup_{v\in X}\frac{\langle \Phi (v),q\rangle}{||v||_X||q||_M}\ge \mu,
\end{array}
\end{equation}
beside the Lipschitz condition (\ref{lip}), we consider that ${\cal X}=X$ and $X\ni v \mapsto \langle\Phi(v),q\rangle$ linear for all $q\in {\cal M}$.

Finally, we consider the nonlinear operator $G\mbox{ : }{\cal X}\to {\cal L}(X, X')$ having the properties
\begin{equation}\label{prog}
\begin{array}{l}
|\langle (Gw)(v),v\rangle|\le \frac{\alpha}{2}||v||_X^2\mbox{ for any }  
w \in {\cal X} \mbox{ and }v\in X
\end{array}
\end{equation}
and there exists $\vartheta>0$ such that
\begin{equation}\label{lv}
||Gw_1-Gw_2||_{{\cal L}(X, X')}\le\vartheta
||w_1-w_2||_X  \mbox{ for any }w_1,w_2\in {\cal X}
\end{equation}

The problem we are dealing with is the following
\begin{equation}\label{spaq}
\begin{array}{l}
\mbox{Find }(u,p)\in {\cal X}\times{\cal M}
\mbox{ : } \\
\langle F'(u),v-u\rangle +\langle (Gu)(u),v-u\rangle+\langle\Phi(v)-\Phi(u),p\rangle \\ 
\ge \langle f,v-u\rangle \mbox{ for any }v\in {\cal X}
\\ \langle\Phi(u),q-p\rangle \le \langle l,q-p\rangle\mbox{ for any }q\in {\cal M}
\end{array}
\end{equation}
where $f\in X'$ and $l\in M'$. 

In what follows, we assume that 
\begin{assumption}\label{ass}
 Problem (\ref{spaq}) has at least a 
solution $(u,p)$ and the component $u$ is unique.
\end{assumption}
We also suppose that, for any solution $(u,p)$ of problem (\ref{spaq}), there exist two constant $c_u>0$ and $d_u>0$ such that
\begin{equation}\label{cdu}
||u||_X\le c_u\mbox{ and }||Gu||_{{\cal L}(X,X')}\le d_u
\end{equation}

When $F'$ and $\Phi$ are linear, ${\cal X}=X$ and 
${\cal M}=M$, $l=0$ and $\vartheta||f||{_X'}/\alpha^2<1$, Assumption 
\ref{ass} is satisfied (Theorem 1.3, page 108 of \cite{gr}). If, additionally, the inf-sup condition is satisfied, then the problem has a unique solution (Theorem 1.4, page 109 of \cite{gr}).
Theorem 1.3, page 167 of \cite{rt77}, also proves that the assumption is satisfied in the case of the Navier-Stokes problem.  

\section{Linearized Uzawa algorithm}
\label{sec3}
\setcounter{equation}{0}

Let us consider a linear symmetric operator $S\mbox{ : }M\to M'$ which is $M$-elliptic and 
continuous, i.e., there exist $\sigma,\;\eta>0$ such that
\begin{equation}\label{sssend}
\begin{array}{l}
\eta||q||_{M}^2\le \langle S(q),q\rangle \mbox{ and } 
||S(q)||_{M'}\le \sigma||q||_{M} 
\mbox{ for any }q\in M
\end{array}
\end{equation}
The inner product and the norm associated with $S$ are denoted by 
respectively. 

We write the Uzawa algorithm associated with problem (\ref{spaq})
as: we start with  
arbitrary $u^0\in {\cal X}$ and $p^0\in {\cal M}$ and at iteration $n+1$, $n\ge 0$, having $u^n\in {\cal X}$ and $p^n\in {\cal M}$ 
we find $u^{n+1}\in {\cal X}$ and $p^{n+1}\in {\cal M}$ by solving
\begin{equation}\label{spaqu}
\begin{array}{l}
u^{n+1}\in {\cal X}\mbox{ : } \\
\langle F'(u^{n+1}),v-u^{n+1}\rangle +\langle (Gu^n)(u^{n+1}),v-u^{n+1}\rangle \\ 
+\langle\Phi(v)-\Phi(u^{n+1}),p^n\rangle  
\ge \langle f,v-u^{n+1}\rangle \mbox{ for any }v\in {\cal X} \\
p^{n+1}\in {\cal M}\mbox{ : } \\ \langle S(p^{n+1}), q-p^{n+1}\rangle \ge \langle S(p^n), q-p^{n+1}\rangle  \\
+\rho\,\left[\langle\Phi(u^{n+1}),q-p^{n+1}\rangle  -\langle l,q-p^{n+1}\rangle\right]
 \mbox{ for any }q\in {\cal M},
\end{array}
\end{equation}
where $\rho$ is a positive constant which will be chosen later on.
The convergence of algorithm (\ref{spaqu}) is proved by
\begin{theorem}\label{th1end}
Let $(u,p)\in {\cal X}\times {\cal M}$ be a solution of problem 
(\ref{spaq})
and $(u^n,p^n)\in {\cal X}\times {\cal M}$, $n\ge 1$, be obtained from algorithm 
(\ref{spaqu}). We assume that
\begin{equation}\label{cond1end}
\begin{array}{l}
2c_u\vartheta<\alpha 
\mbox{ and } 
0<\rho<\frac{\eta}{\gamma^2}(\alpha-2c_u\vartheta) 
\end{array}
\end{equation}
holds. Then,

a) $u^n\to u$ in $X$ as $n\to\infty$,
and any subsequence of $(p^n)_{n}$ 
contains a subsequence $(p_{n_k})_{n_k}$ and there exits a $p_k\in {\cal M}$ such that 
$p_{n_k}\rightharpoonup p_k$ as $n_k\to\infty$, weakly in $M$, and $(u,p_k)$ is a solution of (\ref{spaq}) 

b) if we assume in addition that ${\cal X}=X$, $X\ni v \mapsto \langle\Phi(v),q\rangle$ is linear, for all $q\in {\cal M}$, and the inf-sup condition
(\ref{is}) 
is satisfied, then there exists $\hat N\ge 1$ such that 
\begin{equation}\label{thecc2end}
\begin{array}{l}
||u-u^n||_{X}^2 +||p- p^n||_{M_S}^2 \\
\le \hat C\;C_{\rm rate}^{\hat N-n}
\left(||u-u^{\hat N}||_{X}^2 
+||p- p^{\hat N}||_{M_S}^2\right)
\end{array}
\end{equation}
for any $n> \hat N$, where
\begin{equation}\label{cratend1}
\begin{array}{l}
C_{\rm rate}=\max\left\{\frac{C(\hat\delta)}{A(\hat\delta)},
\frac{D(\hat\delta)}{B}\right\}
=\frac{C(\hat\delta)}{A(\hat\delta)}=\frac{D(\hat\delta)}{B} \\
=\frac{\left\{(1+2C_f^2C_p^2)^2-
4C_f^2C_p^2(1-Cu^2)\right\}^{1/2}-1}{2C_f^2C_p^2}<1,\\ 
\hat C=\frac{\max\left\{A(\hat\delta),B\right\}}{\min\left\{A(\hat\delta),B\right\}} 
\end{array}
\end{equation}
with
\begin{equation}\label{abcdend} 
\begin{array}{l}
A(\hat\delta)=1-\hat\delta C_f^2,\;\;B=C_p^2, \\ C(\hat\delta)=C_u^2+\hat\delta C_f^2,
\;\;D(\hat\delta)=C_p^2-\hat\delta
\end{array}
\end{equation}
\begin{equation}\label{cupfend}
\begin{array}{l}
C_u=\frac{2c_u\vartheta}{\alpha -\frac{\rho\gamma^2}{\eta}},\;C_{p}=\left(\frac{2}{\rho(\alpha -\frac{\rho\gamma^2}{\eta})}\right)^{1/2}\\
C_f=\frac{(2\sigma)^{1/2}}{\mu}\left(\beta+d_u+c_u\vartheta\right) 
\end{array}
\end{equation}
\begin{equation}\label{hdeltaend}
\begin{array}{l}
\hat\delta=\frac{1+2C_f^2C_p^2-\left\{(1+2C_f^2C_p^2)^2-
4C_f^2C_p^2(1-Cu^2)\right\}^{1/2}}{2C_f^2}
\end{array}
\end{equation}
\end{theorem}
The proof of the theorem is given in appendix.
\begin{remark}\label{rem0}
1) We point out again that if $2c_u\vartheta<\alpha$, we can always choose $\rho<\frac{\eta}{\gamma^2}(\alpha-2c_u\vartheta)$ and the convergence condition (\ref{cond1end})  of Theorem \ref{th1end} is satisfied.

2) In view of item b) of Theorem \ref{th1end}, when the inf-sup condition is satisfied, algorithm (\ref{spaqu}) may not converge geometrically from the beginning of the iteration, but only after  a certain number of iterations.
\end{remark}

\section{Linearized Arrow-Hurwicz algorithm}
\label{sec4}
\setcounter{equation}{0}

We consider two linear symmetric and continuous operators, $S_X\mbox{ : }X\to X'$ 
which is X-elliptic and $S_M\mbox{ : }M\to M'$ which is M-elliptic. 
Let  $\sigma_X,\;\eta_X,\;\sigma_M,\;\eta_M>0$ be some constants such that
\begin{equation}\label{ahss}
\begin{array}{l}
\eta_X||v||_X^2\le \langle S_X(v),v\rangle,\mbox{ and }
||S_X(v)||_{X'}\le \sigma_X||v||_X  
\mbox{ for any }v\in X, \mbox{ and }\\
\eta_M||q||_M^2\le \langle S_M(q),q\rangle,\mbox{ and }||S_M(q)||_{M'}\le \sigma_M||q||_M  
 \mbox{ for any }q\in M. 
\end{array}
\end{equation}
The inner products and the norms introduced by $S_X$ and $S_M$ are denoted by 
$(u,v)_{X_S}=\langle S_X(u),v\rangle
\mbox{ and }||v||_{X_S}=(v,v)_{X_S}^{1/2}\mbox{ for any }u,\,v\in X$,
and
$(p,q)_{M_S}=\langle S_M(p),q\rangle
\mbox{ and }||q||_{M_S}=(p,p)_{M_S}^{1/2}\mbox{ for any }p,\,q\in M$,
respectively. 

The linearized Arrow-Hurwicz algorithm for the problem (\ref{spaq}) that we introduce is written:
we start with arbitrary $u^0\in {\cal X}$ and $p^0\in {\cal M}$. At iteration $n+1$, $n\ge 0$, having  $u^n\in {\cal X}$ and $p^n\in {\cal M}$ we find $u^{n+1}\in {\cal X}$ and $p^{n+1}\in {\cal M}$ by solving
\begin{equation}\label{ahuaq}
\begin{array}{l}
u^{n+1}\in {\cal X}\mbox{ : } \\
\langle S_X(u^{n+1}),v-u^{n+1}\rangle\ge \langle S_X(u^{n}),v-u^{n+1}\rangle \\ 
-\rho_X\left[\langle F'(u^{n}),v-u^{n+1}\rangle +\langle (Gu^n)(u^{n+1}),v-u^{n+1}\rangle \right. \\
\left.
+\langle\Phi(v)-\Phi(u^{n+1}),p^n\rangle 
-\langle f,v-u^{n+1}\rangle\right]  \mbox{ for any }v\in {\cal X}, \\ 
p^{n+1}\in {\cal M}\mbox{ : } \\ \langle S_M(p^{n+1}), q-p^{n+1}\rangle \ge \langle S_M(p^n), q-p^{n+1}\rangle  \\
+\rho_M\,\left[\langle\Phi(u^{n+1}),q-p^{n+1}\rangle  -\langle l,q-p^{n+1}\rangle\right]
 \mbox{ for any }q\in {\cal M},
\end{array}
\end{equation}
where $\rho_X$ and $\rho_M$ are positive constants which will be chosen later on. 
This algorithm has been introduced for the homogeneous Navier-Stokes problem in \cite{rt77}, page 221. 
The convergence of algorithm (\ref{ahuaq}) is proved by
\begin{theorem}\label{thah1}
Let $(u,p)\in {\cal X}\times {\cal M}$ be a solution of problem 
(\ref{spaq})
and $(u^n,p^n)\in {\cal X}\times {\cal M}$, $n\ge 1$, are obtained from algorithm 
(\ref{ahuaq}). We assume that
\begin{equation}\label{conc123}
\begin{array}{l}
\frac{\beta+\vartheta c_u+\gamma}{\alpha} < 
\min\left(\frac{1}{\rho_X}\frac{\eta_X}{\beta+\vartheta c_u},\frac{1}{\rho_M}\frac{\eta_M}{\gamma}\right)
\end{array}
\end{equation}
holds. Then,

a) $u^n\to u$ in $X$ as $n\to\infty$,
and any subsequence of $(p^n)_{n}$ 
contains a subsequence $(p_{n_k})_{n_k}$ and there exits a $p_k\in {\cal M}$ such that 
$p_{n_k}\rightharpoonup p_k$ as $n_k\to\infty$, weakly in $M$, and $(u,p_k)$ is a solution of (\ref{ahss}), 

b) if, in addition,  ${\cal X}=X$, $X\ni v \mapsto \langle\Phi(v),q\rangle$ is linear, for all $q\in {\cal M}$, the inf-sup condition
(\ref{is}) is satisfied, and suppose that
\begin{equation}\label{conc135}
\frac{\eta_X}{\rho_X}+\alpha
- \frac{\rho_M\gamma^2}{\eta_M}-\frac{\sigma_X}{\rho_X}>0
\end{equation}
and
\begin{equation}\label{ecuend2}
\frac{\beta+\vartheta c_u}{\frac{\eta_X}{\rho_X}+\alpha
- \frac{\rho_M\gamma^2}{\eta_M}-\frac{\sigma_X}{\rho_X}}<\frac{\frac{\eta_X}{\rho_X}}{\beta+\vartheta c_u}
\end{equation}
 hold, then there exists an $\hat N>0$ such that for any $n> \hat N$ we have
\begin{equation}\label{eqcoend}
\begin{array}{l}
||u-u^{n}||^2_{X} +||p^{n}-p||_{M_S}^2 \\
\le C_{\rm rate}^{n-\hat N}
\frac{\max\left\{A(\varepsilon_{\hat\delta},\hat\delta),B\right\}}{\min\left\{A(\varepsilon_{\hat\delta},\hat\delta),B\right\}}
\left(||u-u^{\hat N}||^2_{X}+||p^{\hat N}-p||_{M_S}^2\right)
\end{array}
\end{equation}
where
\begin{equation}\label{cratend2}
C_{\rm rate}=\max\left\{\frac{C(\varepsilon_{\hat\delta},\hat\delta)}{A(\varepsilon_{\hat\delta},\hat\delta)},
\frac{D(\varepsilon_{\hat\delta})}{B}\right\}<1
\end{equation}
and $\hat\delta$ is the unique solution of
\begin{equation}\label{coo2}
\frac{\frac{\eta_X}{\rho_X}{-\delta(\beta+\vartheta c_u)}}
{3\frac{\sigma_X\sigma_M}{\mu^2}}=\left(\frac{c}{a}\right)^{1/2}
\end{equation}
with the property
\begin{equation}\label{dsend}
\begin{array}{l}
\frac{\beta+\vartheta c_u}{\frac{\eta_X}{\rho_X}+\alpha
- \frac{\rho_M\gamma^2}{\eta_M}-\frac{\sigma_X}{\rho_X}}<\delta
<\frac{\frac{\eta_X}{\rho_X}}{\beta+\vartheta c_u}
\end{array}
\end{equation}
For a certain $\delta>0$,
\begin{equation}\label{edend}
\varepsilon_{\delta}=\frac{1}{2a}\left[b-\left(b^2-4ac\right)^{1/2}\right]
\end{equation}
with
\begin{equation}\label{abcend}
\begin{array}{l}
a=\rho_X^2\frac{3\vartheta^2\sigma_M}{\mu^2}\left(\frac{1}{2}+d_u\right)^2\\
b=\frac{\eta_X}{\rho_X}+\alpha-\frac{\beta}{\delta}
- \frac{\rho_M\gamma^2}{\eta_M} +\rho_X^2\frac{3\vartheta^2\sigma_M}{\mu^2}
\left(\frac{1}{2}+d_u\right)^2\frac{1}{\rho_M} \\
+\rho_X^2\frac{1}{\rho_M}\frac{3\sigma_M}{\mu^2}\left[\beta+\vartheta\left(\frac{1}{2}
+c_u\right)\right]^2 \\
c=\left[\frac{\eta_X}{\rho_X}+\alpha-\frac{\beta}{\delta}
- \frac{\rho_M\gamma^2}{\eta_M} -\frac{\sigma_X}{\rho_X}-\frac{\vartheta c_u}{\delta}
\right]\frac{1}{\rho_M}
\end{array}
\end{equation}
and for some $\delta>0$ and $\varepsilon$,
\begin{equation}\label{eabcdr}
\begin{array}{l}
A(\varepsilon,\delta)= \frac{\eta_X}{\rho_X}+\alpha-\frac{\beta}{\delta}
- \frac{\rho_M\gamma^2}{\eta_M} 
-\rho_X^2\frac{3\varepsilon\vartheta^2\sigma_M}{\mu^2}
\left(\frac{1}{2}+d_u\right)^2 \\
B=\frac{1}{\rho_M} \\
C(\varepsilon,\delta)= \frac{\sigma_X}{\rho_X}+\frac{\vartheta c_u}{\delta}
+\rho_X^2\frac{3\varepsilon\sigma_M}{\mu^2}\left[\beta+\vartheta\left(
\frac{1}{2}
+c_u\right)\right]^2\\
D(\varepsilon)=\frac{1}{\rho_M}-\varepsilon \\
E(\varepsilon,\delta)=-{\delta}\left(\beta+\vartheta c_u\right)+\frac{\eta_X}{\rho_X}
-\frac{3\varepsilon\sigma_X\sigma_M}{\mu^2}
\end{array}
\end{equation}
\end{theorem} 
The proof of the theorem is given in appendix.
\begin{remark}\label{rem1}
1) 
Convergence condition (\ref{conc123}) can be written as
\begin{equation}\label{condd1}
\begin{array}{l}
\rho_X< \alpha\frac{\eta_X}{(\beta+\vartheta c_u)(\beta+\vartheta c_u+\gamma)} \mbox{ and }
\rho_M<\alpha\frac{\eta_M}{\gamma(\beta+\vartheta c_u+\gamma)}
\end{array}
\end{equation}
and conditions (\ref{conc135}) and (\ref{ecuend2}) are equivalent with
\begin{equation}\label{condd0}
\begin{array}{l}
\frac{\rho_X}{\eta_X}(\beta+\vartheta c_u)^2 +\frac{\sigma_X-\eta_X}{\rho_X} +
\frac{\rho_M\gamma^2}{\eta_M}<\alpha
\end{array}
\end{equation}
If $S_X=I_X$, that is, $\sigma_X=\eta_X=1$, the above inequalities are written as
\begin{equation}\label{condd2}
\begin{array}{c}
\rho_X< \alpha\frac{1}{(\beta+\vartheta c_u)(\beta+\vartheta c_u+\gamma)},\;\;\; 
\rho_M<\alpha\frac{\eta_M}{\gamma(\beta+\vartheta c_u+\gamma)}, \\
\rho_X(\beta+\vartheta c_u)^2 +
\rho_M\frac{\gamma^2}{\eta_M}<\alpha
\end{array}
\end{equation}
and therefore, by choosing $S_X=I_X$ and the values of the parameters $\rho_X$ and 
$\rho_M$ as in (\ref{condd2}), the convergence conditions of Theorem \ref{thah1} are satisfied.

2) As in the case of the Uzawa algorithm, in view of item b) of Theorem \ref{thah1}, when the inf-sup condition is satisfied, algorithm (\ref{ahuaq}) may not converge geometrically from the beginning of the iteration, but only after  a certain number of iterations.
\end{remark}

\section{Non-homogeneous Navier-Stokes problem}
\label{sec5}
\setcounter{equation}{0}

In this section, we write the Navier-Stokes problem with non-homogeneous boundary 
conditions in a form suitable for the analysis of the Uzawa and Arrow-Hurwicz algorithms
in the previous sections. 
Also, to verify the previous theoretical predictions we 
present numerical experiments which are performed for a two-dimensional finite element 
problem of fluid flow through a channel with a circular obstacle. 
Finally, we make in this section some comments regarding the convergence of the 
introduced methods resulting from the comparison of the numerical results with other 
results from the  literature.

For a given bounded domain
$\Omega$ in ${\bf R}^d$, $d\le 4$,
with a Lipschitz continuous boundary 
$\Gamma$, we consider the following non-homogeneous Navier-Stokes problem: find the velocity $\ub$ and the pressure $p$ satisfying
\begin{equation}\label{nhns}
\begin{array}{l}
-\nu\Delta \ub  +
\sum_{j=1}^n\ub_j\frac{\partial\ub}{\partial x_j} +\mbox{\bf grad } p = \fb \mbox{ in }\Hb^{-1}(\Omega) \\ 
\mbox{div }\ub=0 \mbox{ in }\Omega \\ 
\ub =\gb \mbox{ on } \Gamma 
\end{array}
\end{equation}
where $\nu$ is the viscosity of the fluid, 
$\fb\in \Hb^{-1}(\Omega)$ and $\gb\in \Hb^{1/2}(\Gamma)$ such that $\int_{\Gamma}\gb\cdot\nb=0$,
where $\nb$ is the unit exterior normal along $\Gamma$. From Theorem 3.5 of 
\cite{gr}, page 32, we get that there exists $\ub_\gb\in \Hb^1(\Omega)$ 
such that 
\begin{equation}\label{g}
\ub_\gb=\gb \mbox{ on }\Gamma \mbox{ and }{\rm div}\; \ub_\gb =0 \mbox{ in }\Omega
\end{equation}
Denoting 
$\hat \ub=\ub-\ub_\gb$, 
problem (\ref{nhns}) reads
\begin{equation}\label{hnhns}
\begin{array}{l}
-\nu\Delta\hat\ub+\sum_{j=1}^d\hat\ub_j\frac{\partial\hat\ub}{\partial x_j}+\sum_{j=1}^d
\hat\ub_j\frac{\partial\ub_\gb}{\partial x_j}
+\sum_{j=1}^d
\ub_{\gb\,j}\frac{\partial\hat\ub}{\partial x_j}  
\\ +\mbox{\bf grad } p =\hat\fb\mbox{ in }\Hb^{-1}(\Omega) \\ 
\mbox{div } \hat\ub=0
\mbox{ in } \Omega\\ 
\hat\ub=0\mbox{ on }\Gamma
\end{array}
\end{equation}
where 
$\hat \fb= \fb+\nu\Delta\ub_\gb-\sum_{j=1}^d\ub_{\gb\,j}\frac{\partial\ub_\gb}{\partial x_j}$.

Writing, for any $\ub,\;\vb,\;\wb\in \Hb^1(\Omega)$,
\begin{equation}\label{a}
a(\ub,\vb)=\nu\sum_{i=1}^d\int_\Omega\mbox{\bf grad } u_i\cdot\mbox{\bf grad } v_i 
\end{equation}
\begin{equation}\label{b}
b(\wb,\ub,\vb)=\sum_{i=1}^d\sum_{j=1}^d\int_\Omega\wb_j\frac{\partial\ub_i}{\partial x_j}\vb_i
\end{equation}
we define the variational formulation of problem (\ref{hnhns}) as: find 
$\hat\ub\in \Hb_0^1(\Omega)$ and $p\in L_0^2(\Omega)$ such that
\begin{equation}\label{vfhns}
\begin{array}{l}
a(\hat\ub,\vb)+b(\hat\ub,\hat\ub,\vb)+b(\hat\ub,\ub_\gb,\vb)+b(\ub_\gb,\hat\ub,\vb) 
\\ -(p,\mbox{div }\vb)_{L^2(\Omega)}  = \langle \hat\fb,\vb\rangle\mbox{ for any }\vb\in \Hb_0^1(\Omega) \\
(q,\mbox{ div }\hat\ub)_{L^2(\Omega)}=0 \mbox{ for any }q\in L_0^2(\Omega)
\end{array}
\end{equation}

Now, let us define the operators
$A\mbox{ : }\Hb_0^1(\Omega)\to \Hb^{-1}(\Omega)$ and
$B\mbox{ : }\Hb_0^1(\Omega)\to {\cal L}\left(\Hb_0^1(\Omega),\Hb^{-1}(\Omega)\right)$
by
\begin{equation}\label{d}
\begin{array}{l}
\langle A\ub,\cdot\rangle=a(\ub,\cdot) \\
\langle(B\wb)(\ub),\cdot\rangle=b(\wb,\ub,\cdot)+b(\ub,\ub_\gb,\cdot)+
b(\ub_\gb,\ub,\cdot)
\end{array}
\end{equation}
Using the above notations, Navier-Stokes problem (\ref{hvfns}) can be written as:
find $\hat\ub\in \Hb_0^1(\Omega)$ and $p\in L_0^2(\Omega)$ such that
\begin{equation}\label{vfns}
\begin{array}{l}
\langle (A\hat\ub,\vb\rangle+\langle (B\hat\ub)(\hat\ub),\vb\rangle+({\bf grad }\,p,\vb)_{L^2(\Omega)} \\ = \langle \hat\fb,\vb\rangle \mbox{ for any }\vb\in \Hb_0^1(\Omega) \\
(\mbox{div }\hat\ub,q)_{L^2(\Omega)}=0\mbox{ for any }q\in L_0^2(\Omega) \\
\end{array}
\end{equation}
where $L_0^2(\Omega)\ni p\mapsto\mbox{\bf grad }p\in \Hb^{-1}(\Omega)$ is taken in the sense of distributions.

We know (see Theorem 3.7 of \cite{gr}, page 35) that, in case of our problem, there is a constant $\mu>0$ for which the inf-sup condition holds,
\begin{equation}\label{infsup}
\inf_{q\in L_0^2(\Omega)}\sup_{\vb\in \Hb_0^1(\Omega)}\frac{(q,\mbox{ div }\vb)_{L^2(\Omega)}}{||\vb||_{X}||p||_{L^2(\Omega)}}\ge\mu
\end{equation}
In view of (\ref{d}), there exists a constant $c_0$ such that
\begin{equation}\label{aa}
c_0\nu||\vb||^2_{\Hb^1(\Omega)}\le\nu|\vb|^2_{\Hb^1(\Omega)}=\langle A\vb,\vb\rangle \mbox{ for any }\vb\in \Hb_0^1(\Omega)
\end{equation}
Also, from Lemma 2.1 of \cite{gr}, page 114, it follows that there exists ${\cal N}>0$ such that
\begin{equation}\label{n}
\begin{array}{l}
b(\wb,\ub,\vb)\le {\cal N} ||\wb||_{\Hb^1(\Omega)}\;||\ub||_{\Hb^1(\Omega)}\;
||\vb||_{\Hb^1(\Omega)} \\
\mbox{for any }\wb,\ub,\vb\in \Hb^1(\Omega)
\end{array}
\end{equation}
In view of this inequality and definition of $B$ in (\ref{d}), we get
\begin{equation}\label{nd1}
||B\wb_1-B\wb_2||_{{\cal L}\left(\Hb_0^1(\Omega),\Hb^{-1}(\Omega)\right)}\le 
{\cal N}||\wb_1-\wb_2||_{\Hb^1(\Omega)}  
\end{equation}
for any $\wb_1,\,\wb_2\in \Hb^1(\Omega)$.

Assuming that
\begin{equation}\label{sg}
|b(\vb,\ub_\gb,\vb)|\le \frac{c_0\nu}{2}|\vb|_{\Hb^1(\Omega)}^2\mbox{ for any }
\vb\in \Hb_0^1(\Omega)
\end{equation}
where $\ub_\gb\in \Hb^1(\Omega)$ satisfies (\ref{g}) and gives the boundary value of the non-homogeneous Navier-Stokes problem (\ref{nhns}), it is proved in \cite{rt77}, 
Theorem 1.6, page 178, that problem (\ref{vfhns}), or (\ref{vfns}), has a unique solution 
if condition
\begin{equation}\label{cond}
\frac{4\cal N}{\nu^2}||\hat \fb||_{\Hb^{-1}(\Omega)}<1
\end{equation} 
is satisfied. We assume in what follows that condition (\ref{sg}) is satisfied.
Using (\ref{aa}) and (\ref{sg}), we get from (\ref{vfhns})
\begin{equation}\label{ub}
||\hat\ub||_{\Hb^1(\Omega)}\le \frac{2}{c_0\nu}||\hat \fb||_{\Hb^{-1}(\Omega)}
\end{equation}
Also, in view of (\ref{d}), 
for any $\wb,\;\vb\in\Hb_0^1(\Omega)$, we have
\begin{equation}\label{bu}
\begin{array}{l}
||B\hat\ub)||_{{\cal L}\left(\Hb_0^1(\Omega),\Hb^{-1}(\Omega)\right)} \le 
{\cal N}\left(||\hat\ub||_{\Hb^1(\Omega)}+2||\ub_\gb||_{\Hb^1(\Omega)}\right) \\ 

\le {\cal N}\left(\frac{2}{c_0\nu}||\hat \fb||_{\Hb^{-1}(\Omega)}+2||\ub_\gb||_{\Hb^1(\Omega)}\right)
\end{array}
\end{equation}

We know (see Lemma 2.2 of \cite{gr}, page 114, for instance) that
\begin{equation}\label{prb}
\begin{array}{l}
b(\wb,\vb,\vb)=0 \mbox{ and } 
b(\wb,\ub,\vb)+b(\wb,\vb,\ub)=0 \\
\mbox{for any }\wb, \ub,  \vb \in \Hb_0^1(\Omega), \mbox{ div }\wb=0
\end{array}
\end{equation}
Since the condition $\mbox{ div }\wb=0$ in the above equation is not satisfied in the Uzawa and Arrow-Hurwicz algorithms, 
it is proposed in 
\cite{rt77} to replace $b(\wb,\ub,\vb)$ by
\begin{equation}\label{hb}
\begin{array}{l}
\hat b(\wb,\ub,\vb)=
\frac{1}{2}\sum_{i=1}^d\sum_{j=1}^d\int_\Omega\wb_j\frac{\partial\ub_i}{\partial x_j}\vb_i
\\ -\frac{1}{2}\sum_{i=1}^d\sum_{j=1}^d\int_\Omega\wb_j\frac{\partial\vb_i}{\partial x_j}\ub_i
\mbox{ for any }\wb,\ub,\vb\in \Hb_0^1(\Omega)
\end{array}
\end{equation}
It is easy to see that
\begin{equation}\label{hbp}
\begin{array}{l}
b(\wb,\ub,\vb)=\hat b(\wb,\ub,\vb)\mbox{ for any }\wb,\ub,\vb\in 
\Hb_0^1(\Omega) \\ \mbox{and } \mbox{div }\wb=0\\
\hat b(\wb,\vb,\vb)=0 
\mbox{ and } 
\hat b(\wb,\ub,\vb)+\hat b(\wb,\vb,\ub)=0 \\
\mbox{for any }\wb, \ub,  \vb \in \Hb_0^1(\Omega)
\end{array}
\end{equation}
and therefore, problem (\ref{vfhns}) is equivalent with
\begin{equation}\label{hvfns}
\begin{array}{l}
a(\hat\ub,\vb)+\hat b(\hat\ub,\hat\ub,\vb)+\hat b(\hat\ub,\ub_\gb,\vb)+\hat b(\ub_\gb,\hat\ub,\vb) \\
-(p,\mbox{div }\vb)_{L^2(\Omega)} = \langle \hat\fb,\vb\rangle\mbox{ for any }\vb\in \Hb_0^1(\Omega) \\
(q,\mbox{ div }\hat\ub)_{L^2(\Omega)}=0 \mbox{ for any }q\in L_0^2(\Omega)
\end{array}
\end{equation}
Introducing, in the place of the operator $B$ defined in (\ref{d}), the operator
$\hat B\mbox{ : }\Hb_0^1(\Omega)\to {\cal L}\left(\Hb_0^1(\Omega),\Hb^{-1}(\Omega)\right)$
defined by
\begin{equation}\label{hd}
\langle(\hat B\wb)(\ub),\cdot\rangle=\hat b(\wb,\ub,\cdot)+\hat b(\ub,\gb,\cdot)+ \hat b(\gb,\ub,\cdot)
\end{equation}
then problem (\ref{vfns}) is written as:
find $\hat\ub\in \Hb_0^1(\Omega)$ and $p\in L_0^2(\Omega)$ such that
\begin{equation}\label{vfns01}
\begin{array}{l}
\langle (A\hat\ub,\vb\rangle+\langle (\hat B\hat\ub)(\hat\ub),\vb\rangle+({\bf grad }\,p,\vb)_{L^2(\Omega)} = \langle \hat\fb,\vb\rangle \\ \mbox{for any }\vb\in \Hb_0^1(\Omega) \\
(\mbox{div }\hat\ub,q)_{L^2(\Omega)}=0\mbox{ for any }q\in L_0^2(\Omega) \\
\end{array}
\end{equation}
We also notice that equations (\ref{n}), (\ref{nd1}), (\ref{sg}) and (\ref{bu})
remain valid if we replace $b$ and $B$ with $\hat b$ and $\hat B$, respectively.

The Navier-Stokes problem with non-homogeneous boundary conditions falls within the framework of the  saddle point problems perturbed by a nonlinear operator described in the previous sections,
problem (\ref{vfns01}) being of the type of problem (\ref{spaq}).
For sake of clarity, we now match the notations used in this section with the general ones in preceding sections. We have

-- $X={\cal X}=\Hb_0^1(\Omega)$, $M={\cal M}=L_0^2(\Omega)$, 

-- $F(\vb)=\frac{\nu}{2}|\vb|_{\Hb^1(\Omega)}^2$ and $\alpha=c_0\nu$ and $\beta=\nu$,

-- $\Phi(\vb)=\mbox{ --div }\vb$ and since  $||\mbox{div }\vb||_{L^2(\Omega)} \le 
||\vb||_{\Hb^1(\Omega)}$ 

for any  $\vb\in \Hb_0^1(\Omega)$ (see Lemma 2.1 (Div-Grad Relation) of \cite{np04}), 

we have $\gamma=1$,

-- $G=\hat B$ and $\vartheta={\cal N}$, 

-- $c_u=\frac{2}{c_0\nu}||\hat f||_{\Hb^{-1}(\Omega)}$ and 
 $d_u={\cal N}\left(\frac{2}{c_0\nu}||\hat f||_{\Hb^{-1}(\Omega)}
+2||\ub_\gb||_{\Hb^1(\Omega)}\right)$.

Finally, we write below, using the notations of the Navier-Stokes problem, the two algorithms studied in the previous sections.

We start the algorithms with  
arbitrary $\hat\ub^0\in X$ and $p^0\in L_0^2(\Omega)$ and at iteration $n+1$, $n\ge 0$, having $\hat\ub^n\in \Hb_0^1(\Omega)$ and $p^n\in L_0^2(\Omega)$ 
we find $\hat\ub^{n+1}\in \Hb_0^1(\Omega)$ and $p^{n+1}\in L_0^2(\Omega)$ by solving:

- for linearized Uzawa algorithm: 
\begin{equation}\label{spuaq100}
\begin{array}{l}
\langle A\hat\ub^{n+1},\vb\rangle+\langle (\hat B\hat\ub^n)(\hat\ub^{n+1}),\vb\rangle-\langle\mbox{div }\vb, p^n\rangle = \langle \hat\fb,\vb\rangle \\ \mbox{for any }\vb\in 
\Hb_0^1(\Omega) 
\\
\langle S(p^{n+1}), q\rangle = 
\langle S(p^n), q\rangle - 
\rho\,\langle\mbox{div }\hat\ub^{n+1},q\rangle  \mbox{for any }q\in L_0^2(\Omega)
\end{array}
\end{equation}

-for linearized Arrow-Hurwicz algorithm:
\begin{equation}\label{ahuaq0}
\begin{array}{l}
\langle S_X(\hat\ub^{n+1}),\vb\rangle= \langle S_X(\hat\ub^{n}),\vb\rangle  
-\rho_X\left[\langle A\hat\ub^{n},\vb\rangle \right. \\
\left. +\langle (\hat B\hat\ub^n)(\hat\ub^{n+1}),\vb\rangle 
-\langle\mbox{div }\vb,p^n\rangle 
-\langle \hat\fb,\vb\rangle\right] \\ \mbox{for any }\vb\in \Hb_0^1(\Omega), \\ 
\langle S_M(p^{n+1}), q\rangle = \langle S_M(p^n), q\rangle  
-\rho_M\,\langle\mbox{div }\hat\ub^{n+1},q\rangle \\
 \mbox{for any }q\in L_0^2(\Omega),
\end{array}
\end{equation}

To find $\ub_\gb\in \Hb^1(\Omega)$ defined (\ref{g}), which gives the boundary value of the non-homogeneous Navier-Stokes problem (\ref{nhns}), we solve the Stokes problem
\begin{equation}\label{ugb}
\begin{array}{l}
-\Delta\ub_\gb+\mbox{\bf grad }p=0 \mbox{ in }\Omega\\
\mbox{div }\ub_\gb =0  \mbox{ in }\Omega \\
\ub_\gb =\gb\mbox{ on }\Gamma
\end{array}
\end{equation}

\subsection{Numerical results}
\label{sec5.1}

\begin{figure}[!t]
  \begin{center}
	\includegraphics[height=4.0cm]{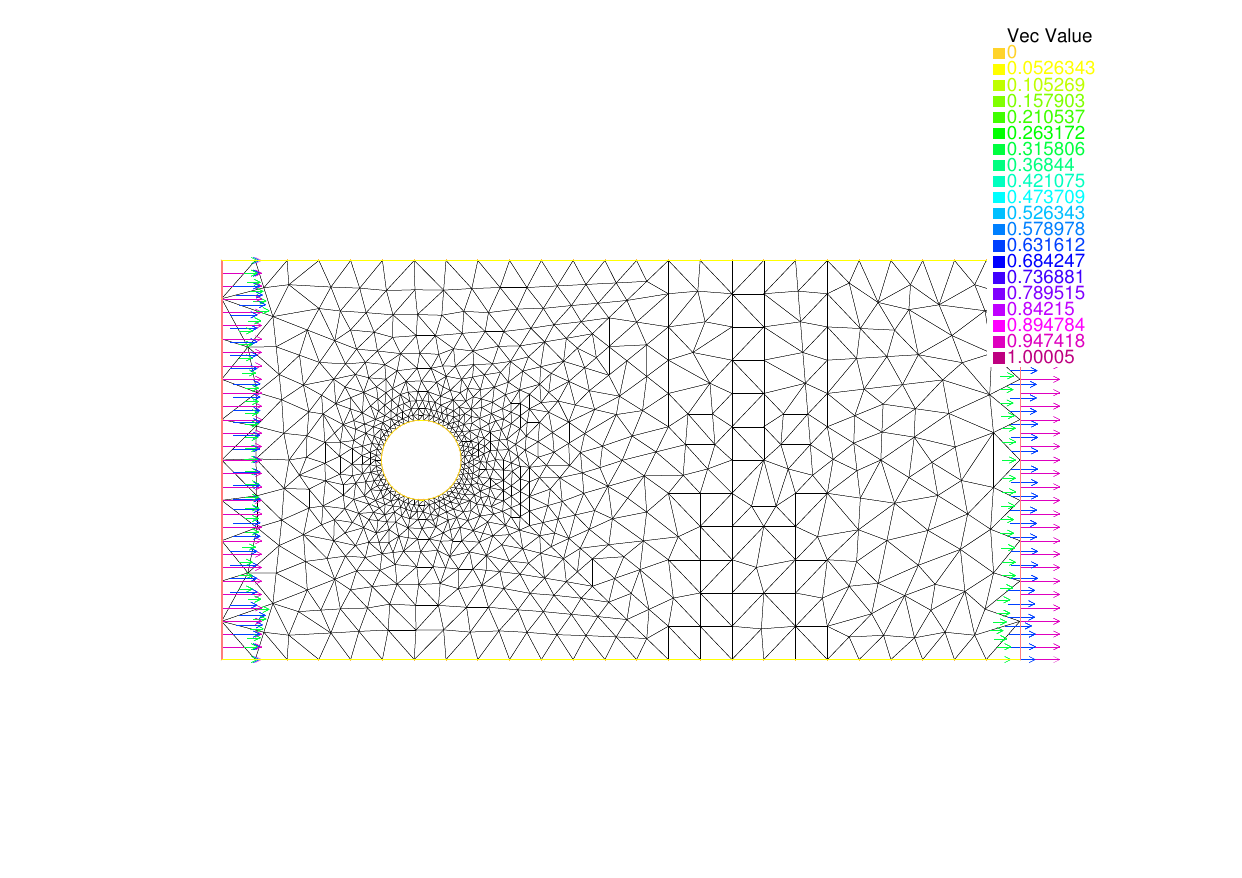}
  \includegraphics[height=4.0cm]{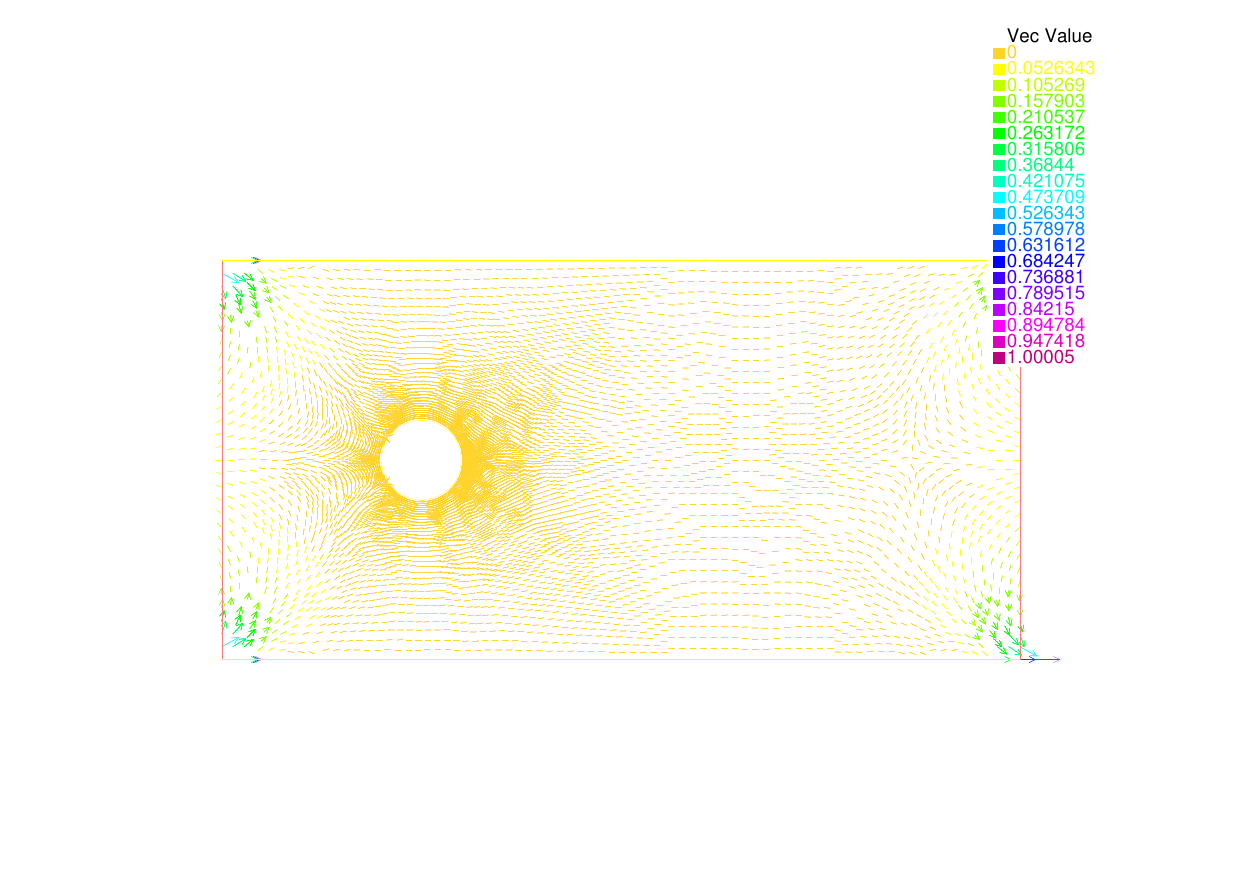}
	\caption{Boundary conditions $\gb$ (left) and their associated 
	divergence-free function $\ub_\gb$ (right)}
  \label{fig:5.1}
	\end{center}
\end{figure}

The numerical experiments have been performed using a finite element Navier-Stokes problem with non-homogeneous boundary conditions having the domain $\Omega$ given by the intersection of the rectangle, with the vertexes $(-5.0,-5.0),\;(15.0,-5.0),\;(15.0,5.0)$
and $(-5.0,5.0)$, with the exterior of the circle having the center at $0,0)$ and the radius of $1.0$. The mesh has 50 nodes on the circle, 25 segments on the horizontal edges and 10 segments on the vertical edges of the rectangle. 
As boundary conditions, we have considered $\gb=1.0$ on the vertical edges of the rectangle and $\gb=0.0$ on the rest of the boundary. 
In Figure \ref{fig:5.1}, we have plotted these boundary conditions $\gb$ as well as the divergence-free function $\ub_\gb$ which is the solution of the Stokes problem (\ref{ugb}),
calculated by the Uzawa method with a relative error between two consecutive approximations of $10^{-12}$. 

In the numerical experiments we have used the P2/P1 finite elements and the iterations have been stopped at a relative error between two consecutive iterations of $10^{-6}$.
Finally, we mention that our computing programs have been written using the FreeFem++
programming language (see \cite{hf}).

To have a point of comparison, we present in the following subsections the numerical results obtained, with Uzawa and Arrow-Hurwicz methods, for the Navier-Stokes problem coupled with the numerical results obtained for the corresponding Stokes problem. 

The initial approximation of the solution in both methods, Uzawa and Arrow-Hurwicz, was the same, $\hat\ub^0=0.$ and $p^0=0.$, for the Stokes problem as well as for the Navier-Stokes problem.

\subsubsection{Linearized Uzawa method}
\label{sec5.1.1}

\begin{figure}[!t]
  \begin{center}
	\includegraphics[height=4.0cm]{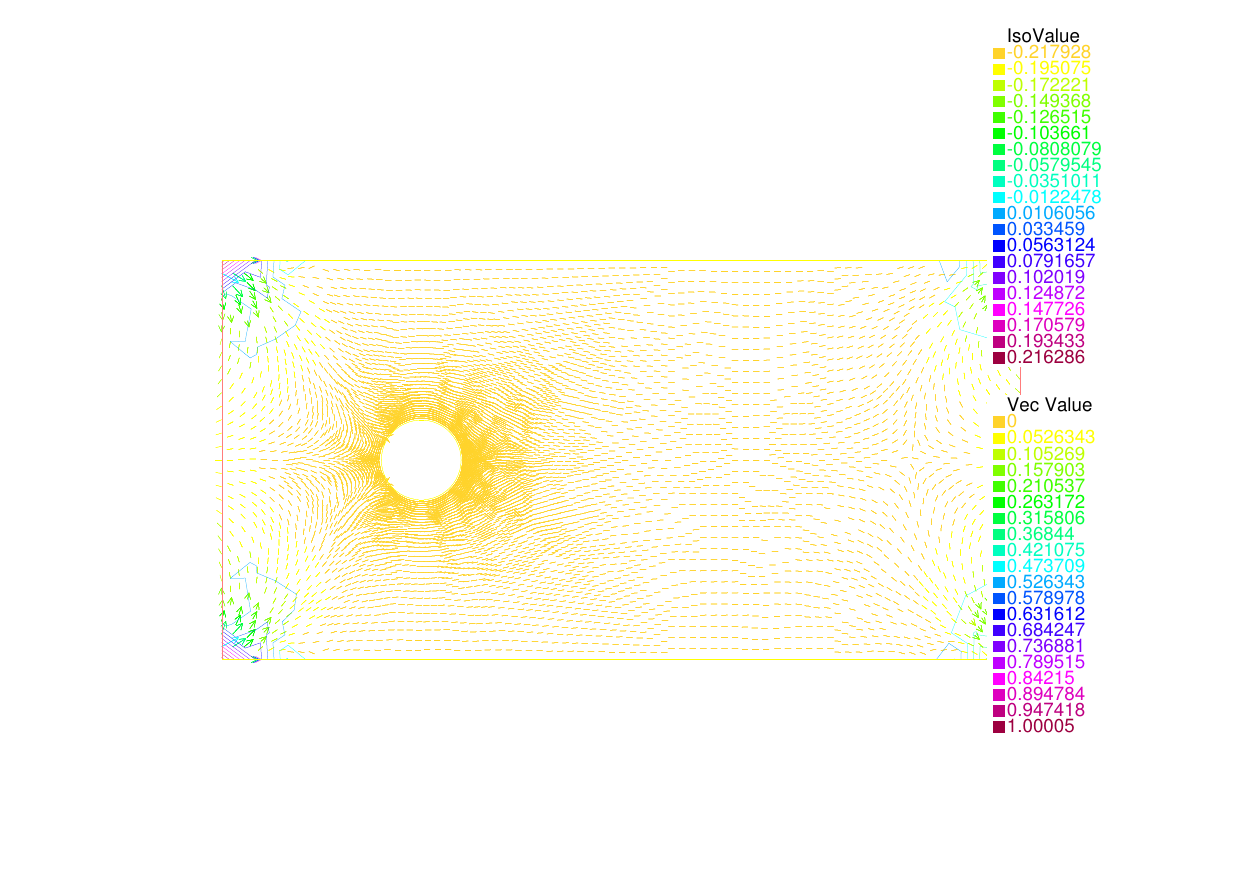}
  \includegraphics[height=4.0cm]{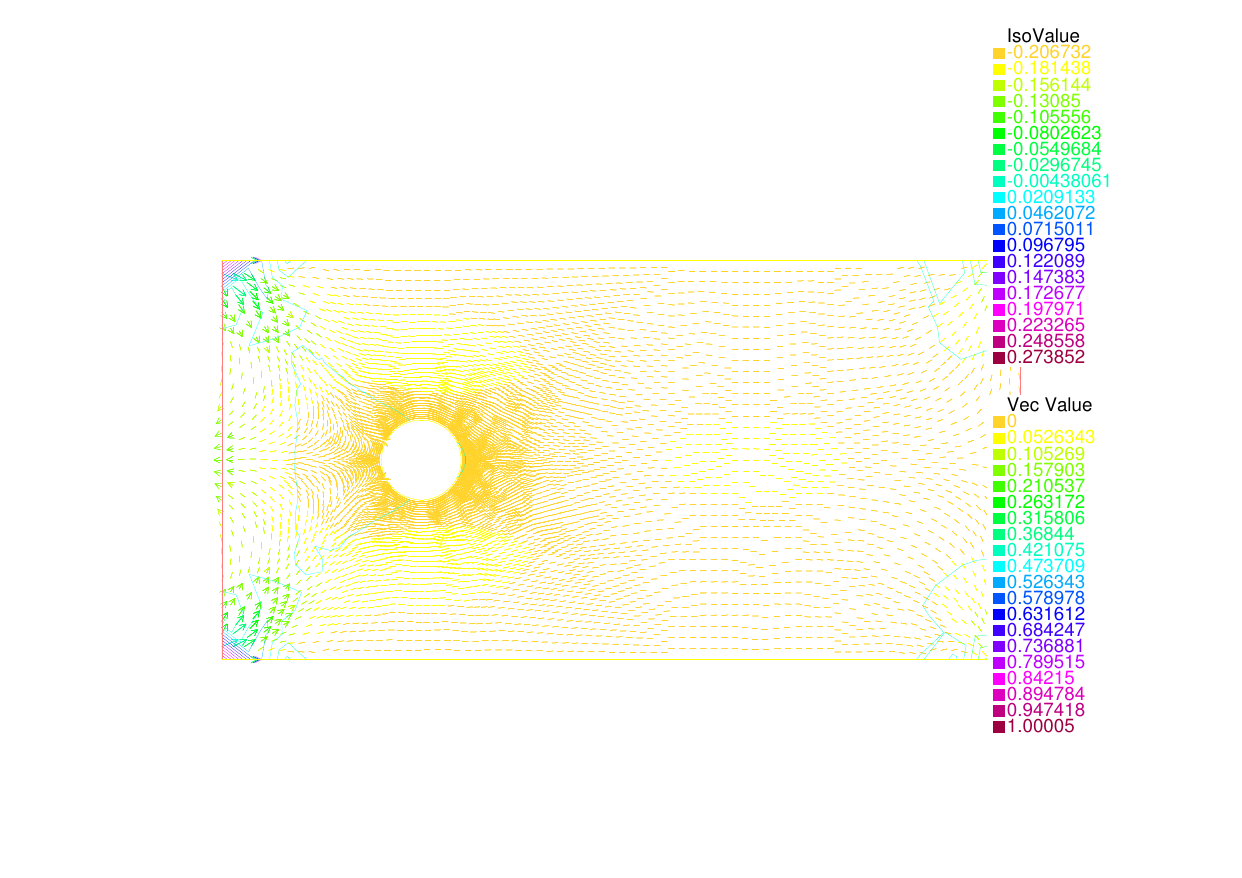}
	\caption{Uzawa solutions for $\nu=0.12$ and $\rho=0.01$: Stokes problem (left) and Navier Stokes problem (right).}
  \label{fig:5.2}
	\end{center}
\end{figure}

In Figure \ref{fig:5.2}, we have plotted the solutions obtained with the Uzawa method, with $\nu=0.12$ and $\rho=0.01$, for the Stokes and Navier Stokes problems.

Tables \ref{tab:5.1} and \ref{tab:5.2} contain the number of iterations, depending on the viscosity $\nu$ and the parameter $\rho$, obtained by the Uzawa method for the Navier-Stokes problem and its corresponding Stokes problem. For both problems, the Uzawa algorithm has been stopped at a relative error between two consecutive iterations of $10^{-6}$. 
We notice that the number of iterations in the two tables are quite close.

\begin{table}[t!]
\caption{Number of iterations of the Uzawa method depending on the viscosity $\nu$ and the parameter $\rho$ - Stokes problem.}
{
\tabcolsep=7pt
\begin{tabular}{cccccccccc}
$\nu\,\backslash\,\rho\,$&0.01&0.25&0.50&0.75&1.00&1.25&1.50&1.75&2.00\\
0.12&788&-&-&-&-&-&-&-&- \\
0.15&954&-&-&-&-&-&-&- \\
0.25&1474&87&-&-&-&-&-&-&- \\
0.5&2649&164&87&-&-&-&-&-&- \\
0.75&3731&237&127&87&421&-&-&-&- \\
1.0&4757&308&166&114&88&71&-&-&- \\
1.25&5739&378&204&141&108&88&74&-&- \\
1.5&6682&445&241&167&128&104&88&76&420  \\
1.75&7590&512&277&192&148&121&102&88&78 \\
2.0&8466&577&313&218&168&137&116&100&88 \\
5.0&17274&1290&708&497&385&316&268&234&207 \\
10.0&28230&2329&1293&912&710&584&498&434&386 
\end{tabular}
}
\label{tab:5.1}
\end{table}

\begin{figure}[!t]
  \begin{center}
\includegraphics[height=4.0cm]{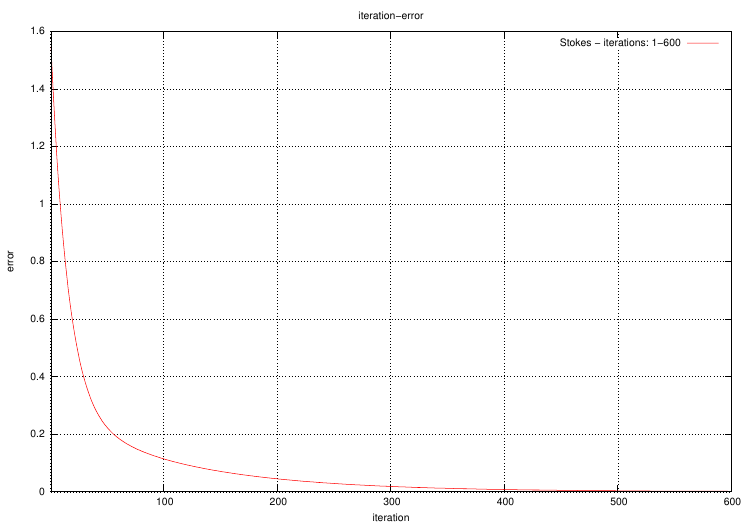}
\includegraphics[height=4.0cm]{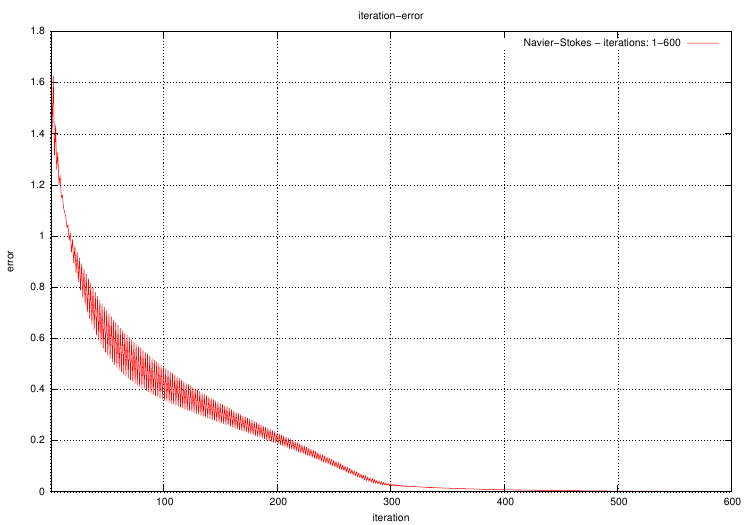}
\includegraphics[height=4.0cm]{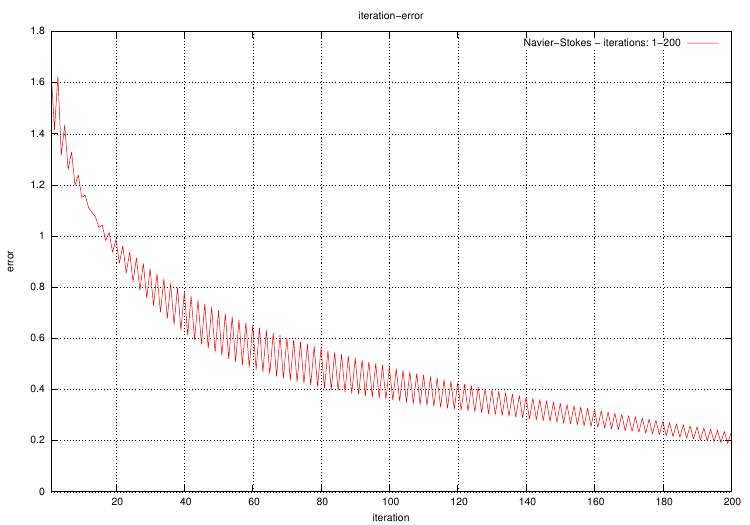}
\includegraphics[height=4.0cm]{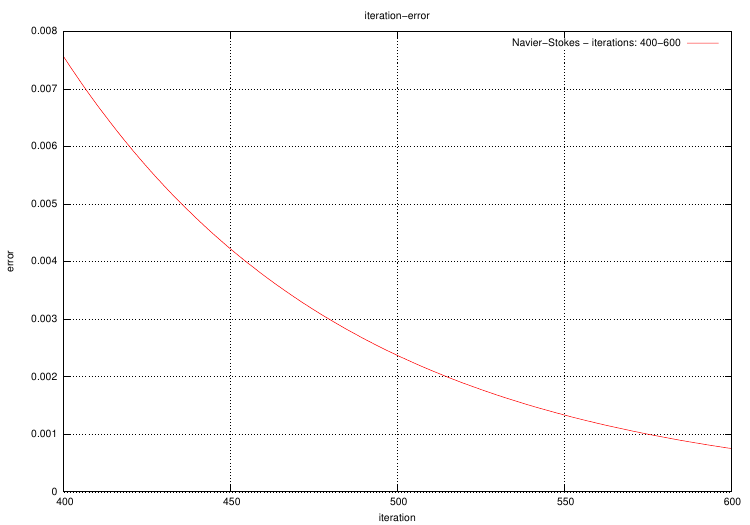}
	\caption{Absolute error relative to the exact solution during the first 600 iterations when $\nu=0.12$ and $\rho=0.01$: 
for the Stokes problem (top left) and Navier-Stokes problem (top right) for the iterations 1-600, and for the Navier-Stokes problem for the iterations 1-200 (bottom left) and the iterations 400-600 (bottom right).}
  \label{fig:5.3}
	\end{center}
\end{figure}

\begin{table}[t!]
\caption{Number of iterations of the Uzawa method depending on the viscosity $\nu$ and the parameter $\rho$ - Navier-Stokes problem}
{
\tabcolsep=7pt
\begin{tabular}{ccccccccccc}
$\nu\,\backslash\,\rho$&0.01&0.25&0.50&0.75&1.00&1.25&1.50&1.75&2.00 \\
0.12&816&-&-&-&-&-&-&-&- \\
0.15&1021&-&-&-&-&-&-&-&- \\
0.25&1495&84&-&-&-&-&-&-&- \\
0.5&2338&148&78&-&-&-&-&-&- \\
0.75&3601&228&122&84&169&-&-&-&- \\
1.0&4656&300&161&111&85&69&-&-&- \\
1.25&5629&368&198&137&105&86&72&-&- \\
1.5&6552&435&235&163&125&102&86&74&230 \\
1.75&7436&500&271&188&145&118&100&86&76 \\
2.0&8288&565&306&213&164&134&113&98&87 \\
5.0&16946&1272&699&490&380&312&265&231&204 \\  
10.0&27848&2309&1282&904&704&579&494&431&383 \\  
\end{tabular}
}
\label{tab:5.2}
\end{table}
In Remark \ref{rem0} we have predicted that Algorithm (\ref{spaqu}) may converge geometrically only after a certain number of iterations but not from the beginning of the iteration. 
Figure \ref{fig:5.3} shows the curves of the absolute errors relative to the exact solutions during the first 600 iterations, when $\nu=0.12$ and $\rho=0.01$, for the Navier-Stokes problem and its corresponding Stokes problem. The exact solutions of Stokes and Navier-Stokes problems have been considered the numerical solutions obtained by the Uzawa algorithm with a relative error between two consecutive approximations of $10^{-12}$.
These curves are shown in the two plots of the upper row of the figure. We see that Uzawa method converges geometrically from the beginning of the iteration for the Stokes problem, while the convergence exhibits initial oscillations for the Navier-Stokes problem. For better visualization, a zoomed-in view of this curve is shown in the two graphs in the lower row of the figure (iterations 1-200 and 400-600).

\begin{figure}[!t]
  \begin{center}
\includegraphics[height=4.0cm]{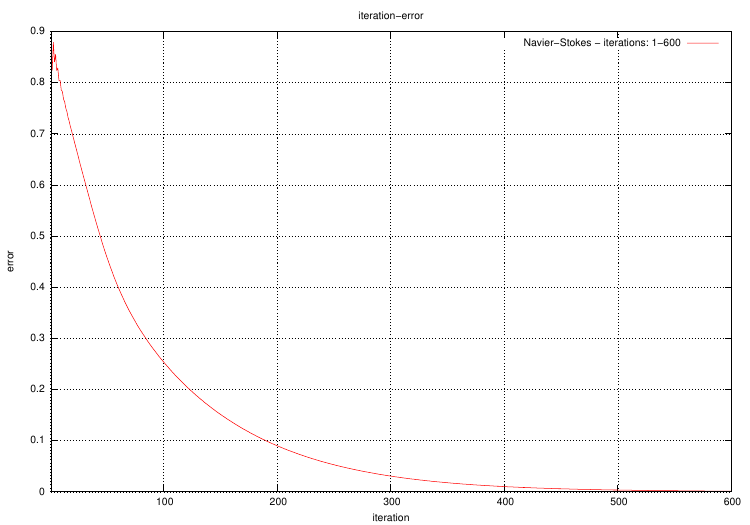}
\includegraphics[height=4.0cm]{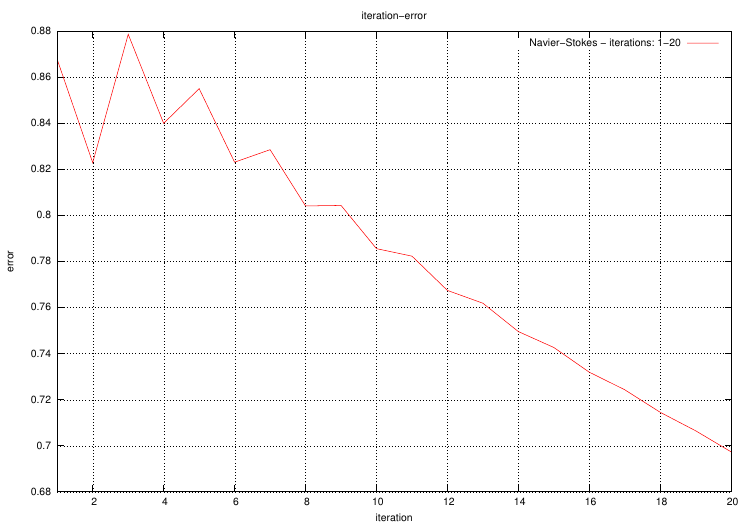}
	\caption{Absolute error relative to the exact solution during the first 600 iterations when $\nu=0.12$ and $\rho=0.01$ (left) and a zoomed-in view for the iterations 1-20 (right) - solution Stokes as the initial approximation.}
  \label{fig:5.4}
	\end{center}
\end{figure}

As we said in the Introduction, to compare our numerical results with those in 
\cite{chs15} and \cite{chs17},
we have again plotted in Figure \ref{fig:5.4}, for the Navier-Stokes problem, the curve of absolute errors corresponding to $\nu=0.12$ and $\rho=0.01$,
but the method having as an starting approximation its corresponding Stokes solution, as in the cited papers. 
The number of iterations to reach the absolute error relative to the exact solution of 
$10^{-6}$ was not significantly different from that obtained with vanishing boundary conditions, even larger (1177 iterations for vanishing initial approximation and 1203 iterations for Stokes solution as an  initial approximation), and the convergence only became geometrical after a certain number iterations. 
We can conclude that the method has a geometric convergence rate throughout the iteration only if the problem has homogeneous boundary conditions, as it is proved in \cite{chs15}.

\subsubsection{Linearized Arrow-Hurwicz method}
\label{sec5.1.2}

\begin{figure}[!t]
  \begin{center}
\includegraphics[height=4.0cm]{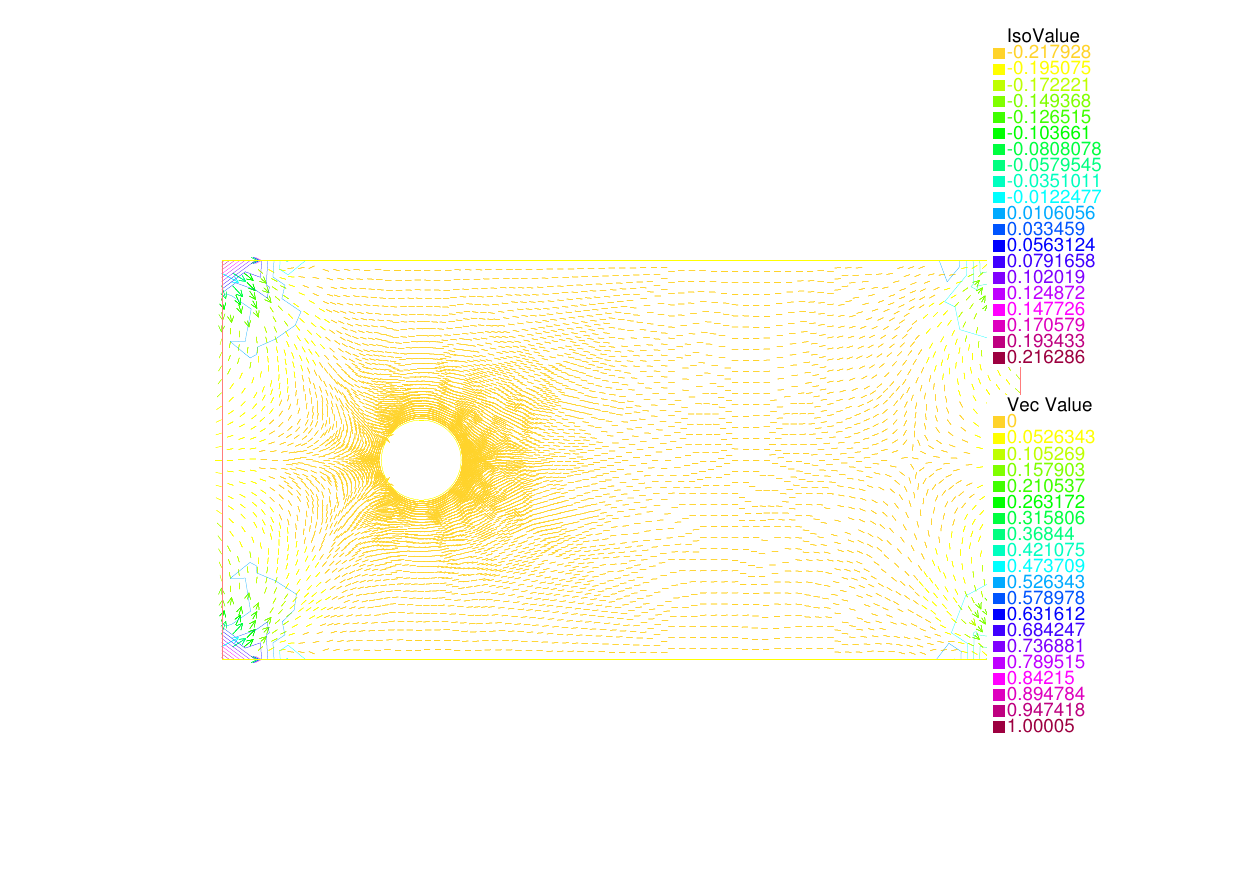}
\includegraphics[height=4.0cm]{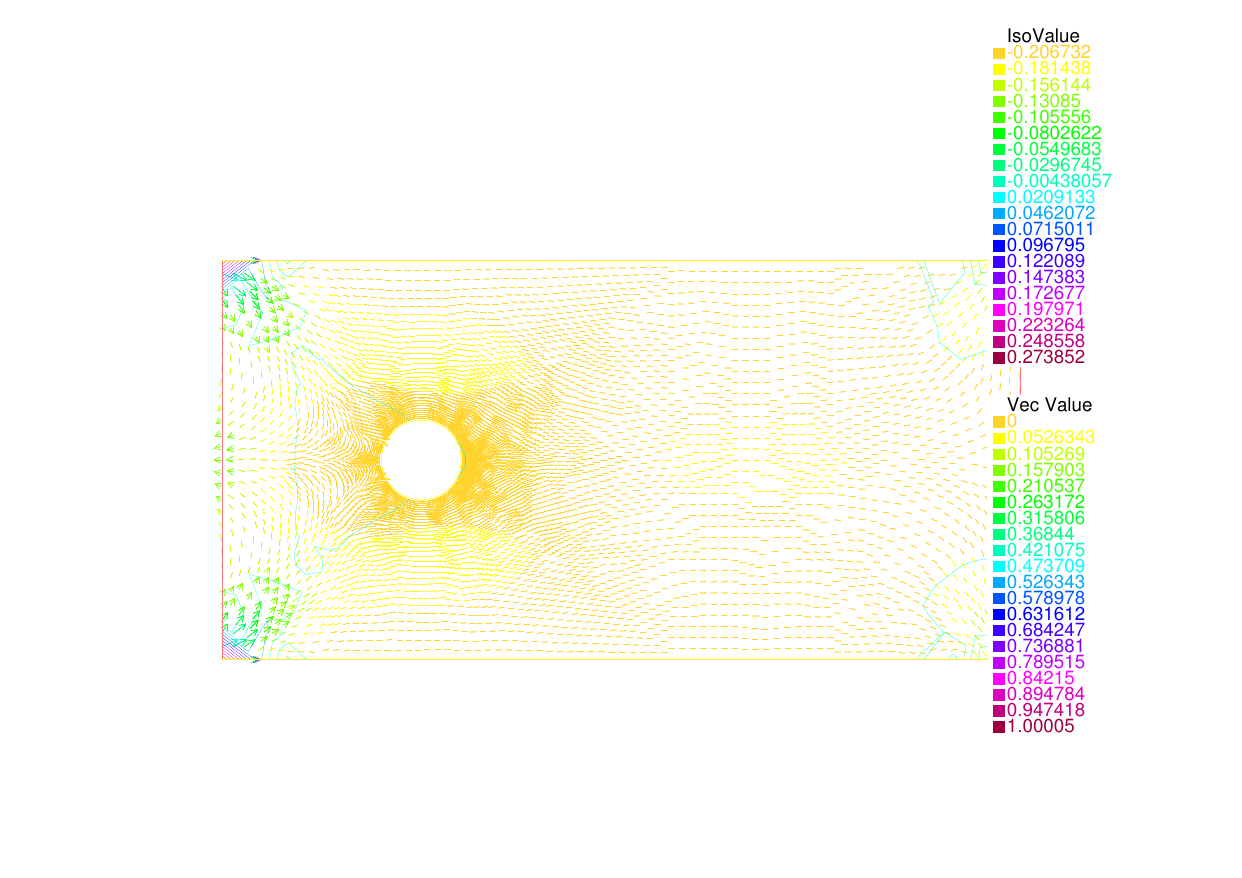}
	\caption{Arrow-Hurwicz solutions for $\nu=0.12$ and $\rho_X=1.0,\;\rho_M=0.01$: Stokes problem (left) and Navier-Stokes problem (right)}
  \label{fig:5.5}
	\end{center}
\end{figure}

Numerical results for the linearized Arrow-Hurwicz method are similar with those for Uzawa method.
In Figure \ref{fig:5.5}, the Arrow-Hurwicz solutions, for $\nu=0.12$ and $\rho_X=1.0$ and 
$\rho_M=0.01$, of the Navier-Stokes problem and its corresponding Stokes problem are plotted.

\begin{figure}[!t]
  \begin{center}
\includegraphics[height=4.0cm]{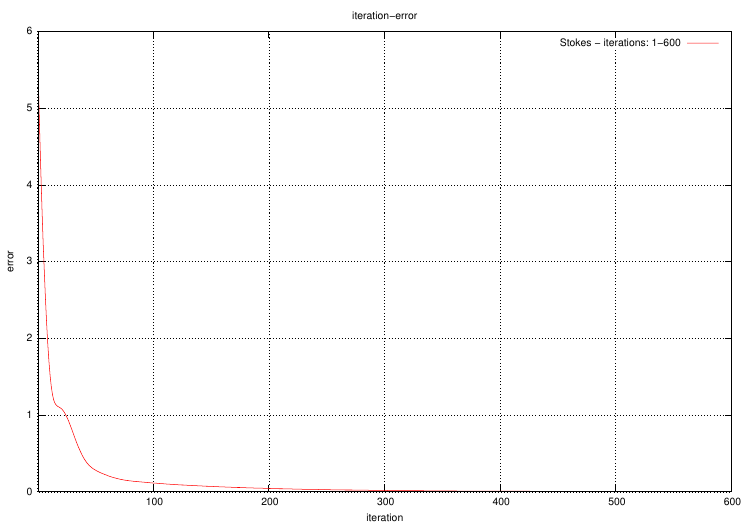}
\includegraphics[height=4.0cm]{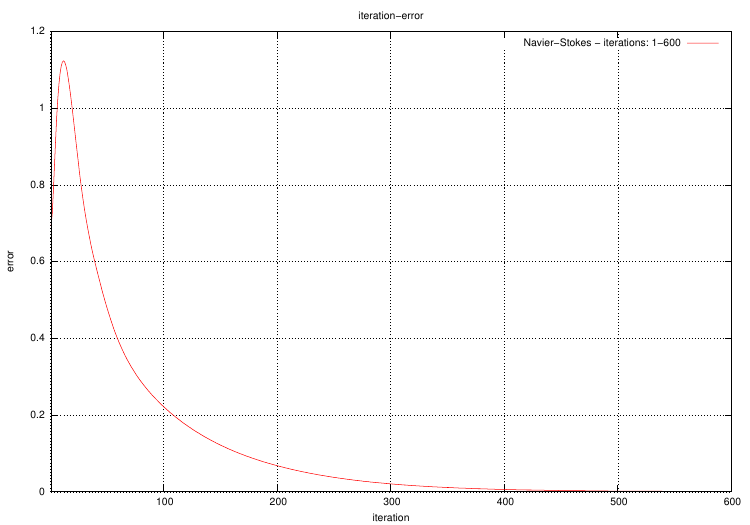}
\includegraphics[height=4.0cm]{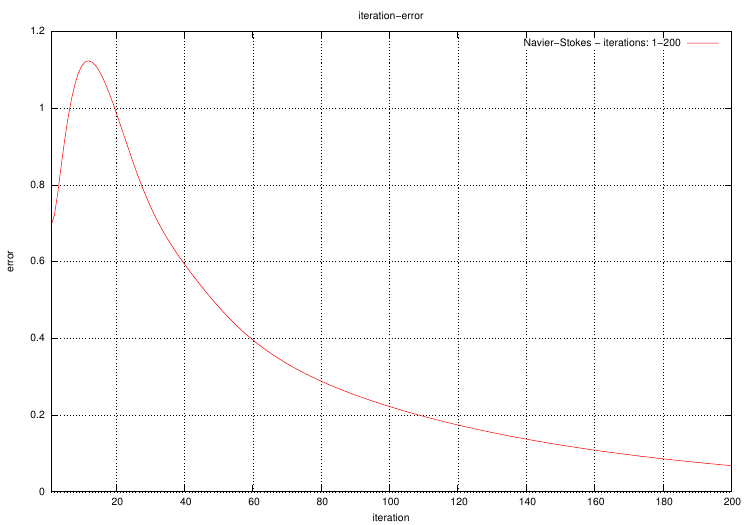}
\includegraphics[height=4.0cm]{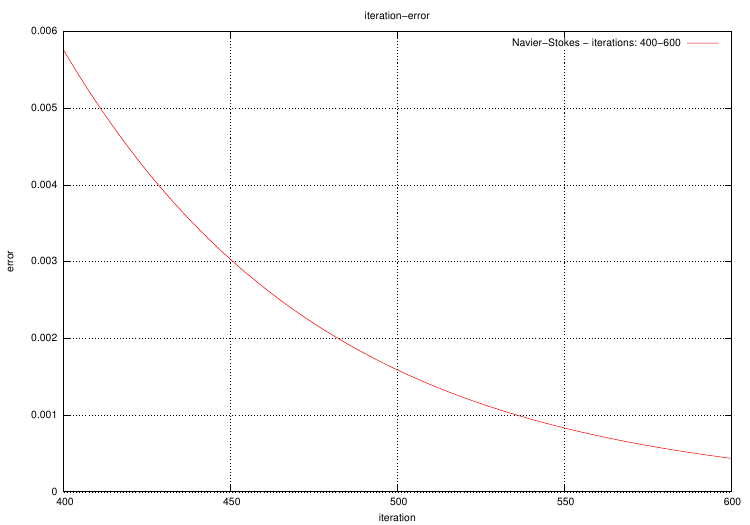}
	\caption{Absolute error relative to the exact solution during the first 600 iterations when $\nu=0.12$, $\rho_X=1.0$ and $\rho_M=0.01$: for the Stokes problem 
(top left) and Navier-Stokes problem (top right) for the iterations 1-600, and
for the Navier-Stokes problem for the iterations 1-200 (bottom left) and
the iterations 400-600 (bottom right).}
  \label{fig:5.6}
	\end{center}
\end{figure}

To see the dependence of the number of iterations on the parameter $\rho_M$ and the viscosity $\nu$ of the Arrow–Hurwicz method, the number of iterations is 
given with respect to the pair of parameters $(1.0,\rho_M)$ and the viscosity $\nu$ in Tables \ref{tab:5.3} and \ref{tab:5.4} for the Stokes and Navier-Stokes problems, respectively.
Similarly, in Tables \ref{tab:5.5} and \ref{tab:5.6}, the number of iterations is given with respect to 
$(\rho_X,1.0)$ and $\nu$ for the dependence of the Arrow–Hurwicz method of $\rho_X$ and 
$\nu$, for the two problems. In all cases, the number of iterations for the Stokes and Navier-Stokes problems are very close.
\begin{table}[t!]
\caption{Number of iterations depending on the viscosity $\nu$ and the pair of parameters $(1.0,\rho_M)$ - Arrow-Hurwicz method for Stokes problem.}
{
\tabcolsep=4pt
\begin{tabular}{cccccccccccc}
$(\rho_X,\rho_M)\,\backslash\,\nu$&0.01&0.25&0.50&0.75&1.00&1.25&1.50&1.75&2.00 \\
(1.0,0.01)&2379&1461&2645&3730&4757&5740&6684&7592&- \\
(1.0,0.25)&2761&96&156&235&308&379&448&515&- \\
(1.0,0.5)&2854&99&77&124&166&205&243&-&- \\
(1.0,0.75)&2905&103&46&84&114&143&-&-&- \\
(1.0,1.0)&2945&105&43&63&88&839&-&-&- \\
(1.0,1.25)&2980&106&44&50&71&-&-&-&- \\
(1.0,1.5)&3022&105&45&41&-&-&-&-&- \\
(1.0,1.75)&3045&108&46&-&-&-&-&-&- \\
(1.0,2.0)&3095&109&192&-&-&- \\
(1.0,5.0)&-&-&-&-&-&-&-&-&- \\

\end{tabular}
}
\label{tab:5.3}
\end{table}
\begin{table}[t!]
\caption{Number of iterations depending on the viscosity $\nu$ and the pair of parameters $(1.0,\rho_M)$ - Arrow-Hurwicz method for Navier-Stokes problem.}
{
\tabcolsep=4pt
\begin{tabular}{cccccccccccc}
$(\rho_X,\rho_M)\,\backslash\,\nu$&0.01&0.25&0.50&0.75&1.00&1.25&1.50&1.75&2.00 \\
(1.0,0.01)&-&1480&2336&3601&4656&5630&6552&7435&- \\
(1.0,0.25)&-&98&141&225&300&370&437&503&- \\
(1.0,0.5)&-&98&69&119&161&200&237&-&- \\
(1.0,0.75)&-&99&42&81&111&139&-&-&- \\
(1.0,1.0)&-&99&42&60&85&278&-&-&- \\
(1.0,1.25)&-&100&43&48&69&-&-&-&- \\
(1.0,1.5)&-&103&43&39&-&-&-&-&- \\
(1.0,1.75)&-&105&45&-&-&-&-&-&- \\
(1.0,2.0)&-&114&101&-&-&-&-&-&- \\
(1.0,5.0)&-&-&-&-&-&-&-&-&- 

\end{tabular}
}
\label{tab:5.4}
\end{table}
\begin{table}[t!]
\caption{Number of iterations depending on the viscosity $\nu$ and the pair of parameters $(\rho_X,1.0)$ - Arrow-Hurwicz method for Stokes problem.}
{
\tabcolsep=4pt
\begin{tabular}{cccccccccccc}
$(\rho_X,\rho_M)\,\backslash\,\nu$&0.01&0.25&0.50&0.75&1.00&1.25&1.50&1.75&2.0 \\
(0.01,1.0)&-&11250&5444&3720&2743&2209&1833&1520&1358 \\
(0.25,1.0)&11502&445&218&139&100&81&111&136&159 \\
(0.5,1.0)&5811&220&102&63&77&103&125&147&168 \\
(0.75,1.0)&3912&142&63&58&84&108&129&150&- \\
(1.0,1.0)&2945&105&43&63&88&839&-&-&- \\
(1.25,1.0)&2368&80&36&66&-&-&-&-&- \\
(1.5,1.0)&1990&66&41&-&-&-&-&-&- \\
(1.75,1.0)&1709&54&-&-&-&-&-&-&- \\
(2.0,1.0)&1511&189&-&-&-&-&-&-&- \\
(5.0,1.0)&-&-&-&-&-&-&-&-&- 

\end{tabular}
}
\label{tab:5.5}
\end{table}
\begin{table}[t!]
\caption{Number of iterations depending on the viscosity $\nu$ and the pair of parameters $(\rho_X,1.0)$ - Arrow-Hurwicz method for Navier-Stokes problem.}
{
\tabcolsep=5pt
\begin{tabular}{cccccccccccc}
$(\rho_X,\rho_M)\,\backslash\,\nu$&0.01&0.25&0.50&0.75&1.00&1.25&1.50&1.75&2.0 \\
(0.01,1.0)&-&8100&4124&2862&2138&1683&1414&1188&1069 \\
(0.25,1.0)&-&403&198&125&90&78&110&134&156 \\
(0.5,1.0)&-&205&95&59&75&100&123&144&164 \\
(0.75,1.0)&-&134&61&55&82&105&126&147&- \\
(1.0,1.0)&-&99&42&60&85&278&-&-&- \\
(1.25,1.0)&-&79&32&63&-&-&-&-&- \\
(1.5,1.0)&-&68&37&-&-&-&-&-&- \\
(1.75,1.0)&-&69&-&-&-&-&-&-&- \\
(2.0,1.0)&-&739&-&-&-&-&-&-&- \\
(5.0,1.0)&-&-&-&-&-&-&-&-&- 

\end{tabular}
}
\label{tab:5.6}
\end{table}
Figure \ref{fig:5.6} shows the curves of the absolute errors relative to the exact 
solutions during the first 600 iterations, when $\nu=0.12$ $\rho_X=1.0$ and 
$\rho_M=0.01$, for the Navier-Stokes problem and its corresponding Stokes problem. As in the case of Uzawa method, for the exact solutions of Stokes and Navier-Stokes problems, the numerical solutions obtained by the Arrow-Hurwicz algorithm with a relative error between two consecutive approximations of $10^{-12}$ have been considered. We notice again that
the Arrow-Hurwicz method converges geometrically from the beginning of the iteration for the Stokes problem, while the convergence exhibits initial oscillations for the Navier-Stokes problem. 

\begin{figure}[!t]
  \begin{center}
\includegraphics[height=4.0cm]{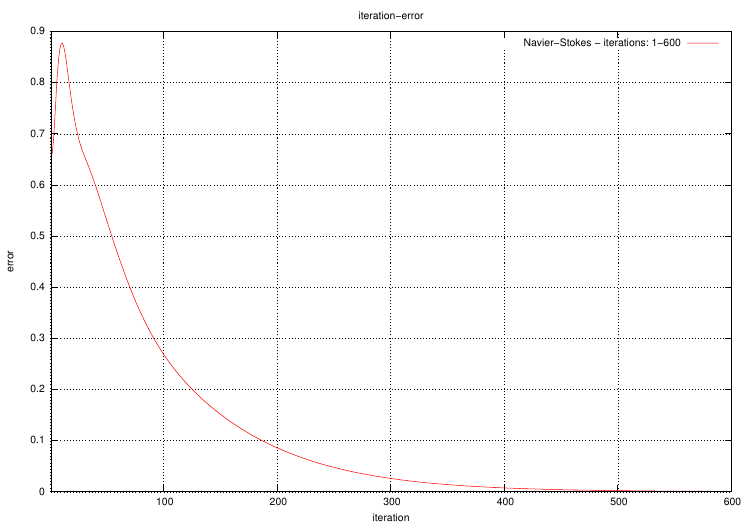}
\includegraphics[height=4.0cm]{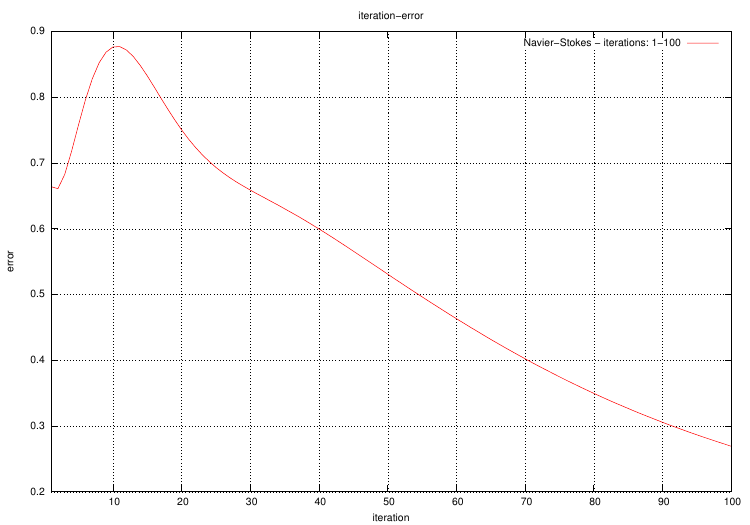}
	\caption{Absolute error relative to the exact solution during the first 600 iterations when $\nu=0.12$ $\rho_X=1.0$ and $\rho_M=0.01$ (left) and a zoomed-in view for the iterations 1-100 (right) - solution Stokes as the initial approximation.}
  \label{fig:5.7}
	\end{center}
\end{figure}

Similar plots to those in Figure \ref{fig:5.6}, when the starting approximation of the Arrow-Hurwicz method was zero, are given in Figure \ref{fig:5.7} for the Navier-Stokes problem, when the starting approximation was the solution of the corresponding Stokes problem. Also the number of iterations to reach an absolute error relative to the exact solution of $10.^{-6}$ in the two cases was similar to that of the Uzawa method: for vanishing boundary conditions of 1071 iterations and, for the solution of the corresponding Stokes problem, of 1089 iterations. 
Similarly with the case of the Uzawa method, we can conclude that the Arrow-Hurwicz method has a geometric convergence rate throughout the iteration only if the Navier-Stokes problem has homogeneous boundary conditions, as shown in \cite{chs15}.

\section{Conclusions}
\label{sec6}
\setcounter{equation}{0}

In this paper, we have introduced, in general Hilbert spaces, a saddle point problems perturbed by a Navier-Stokes type operator. 
To solve this problem, we have introduced the linearized Uzawa and linearized Arrow-Hurwicz algorithms, and their convergence were analyzed in Theorems \ref{th1end} and \ref{thah1}, respectively. 
The conclusions of the two theorems are similar for the two algorithms.
When the inf-sup
condition is not satisfied, it is obtained that the sequence of the
unknown corresponding to, say, the velocity strongly converges whereas the sequence
corresponding to the pressure weakly converges.
Assuming that the inf-sup condition
is satisfied, it is found that the two sequences strongly converge. It is proved that, in this case, the
convergence may not be geometrical from the beginning of the iteration, but that
from a certain number of iterations, it becomes geometrical and we write an explicit
expression of the convergence rate as a function of the problem data. 
A Navier-Stokes problem with non-homogeneous boundary conditions is a particular case of the general introduced problem. The numerical results given for a two-dimensional problem of the fluid flow in a channel containing a circular obstacle are in a good agreement with the theoretical convergence results. 
The convergence of the methods have been compared 
with  other results from the literature and we concluded that the methods converge geometrically from the very beginning of the iteration only if the problem has homogeneous boundary conditions.

\begin{appendix}
\section{Appendix}
\begin{proof}[Proof of Theorem \ref{th1end}]
a) From (\ref{spaq}) and (\ref{spaqu}), we get
\[
\begin{array}{l}
\langle F'(u)-F'(u^{n+1}),u-u^{n+1}\rangle +\langle (Gu)(u)-(Gu^n)(u^{n+1}),u-u^{n+1}\rangle \\ +\langle\Phi(u)-\Phi(u^{n+1}),p-p^n\rangle \le 0
\end{array}
\]
or
\[
\begin{array}{l}
\langle F'(u)-F'(u^{n+1}),u-u^{n+1}\rangle 
+\langle (Gu-Gu^{n})(u),u-u^{n+1}\rangle \\
+\langle (Gu^n)(u-u^{n+1}),u-u^{n+1}\rangle
+\langle\Phi(u)-\Phi(u^{n+1}),p-p^n\rangle \le 0 
\end{array}
\]
and using (\ref{spineq}), (\ref{prog}), (\ref{lv}) and  (\ref{cdu}), we have
\begin{equation}\label{in1end}
\begin{array}{l}
\frac{\alpha}{2}||u-u^{n+1}||_{X}^2  \le 
c_u\vartheta||u-u^n||_{X}||u-u^{n+1}||_{X} \\
-\langle\Phi(u)-\Phi(u^{n+1}),p-p^n\rangle
\end{array}
\end{equation}
From (\ref{spaq}) and (\ref{spaqu}), we have
\[
\begin{array}{l}
 
\langle S(p)-S(p^{n+1}), p-p^{n+1}\rangle \\ \le \langle S(p)- S(p^n), p-p^{n+1}\rangle  
+\rho\,\langle\Phi(u)-\Phi(u^{n+1}),p-p^{n+1}\rangle \\ \\

\end{array}
\]
or
\[
||p- p^{n+1}||_{M_S}^2\le \langle p-p^n,p-p^{n+1}\rangle_{M_S}  
+\rho\,\langle\Phi(u)-\Phi(u^{n+1}),p-p^{n+1}\rangle
\]
i.e.,
\begin{equation}\label{in2end}
\begin{array}{l}
||p- p^{n+1}||_{M_S}^2 +||p^n- p^{n+1}||_{M_S}^2-||p- p^n||_{M_S}^2 \\ 
\le 2\rho\langle\Phi(u)-\Phi(u^{n+1}),p-p^{n+1}\rangle 
\end{array}
\end{equation}
In view of (\ref{in1end}) and (\ref{in2end}), we get
\[
\begin{array}{l}
\frac{\alpha}{2}||u-u^{n+1}||_X^2 
+\frac{1}{2\rho}||p- p^{n+1}||_{M_S}^2 +\frac{1}{2\rho}||p^n- p^{n+1}||_{M_S}^2  -\frac{1}{2\rho}||p- p^n||_{M_S}^2 \\
\le c_u\vartheta||u-u^n||_{X}
||u-u^{n+1}||_{X}  +\langle\Phi(u)-\Phi(u^{n+1}),p^n-p^{n+1}\rangle
\end{array}
\]
and therefore, using (\ref{lip}) and (\ref{sssend}), we have
\[
\begin{array}{l}
\frac{\alpha}{2}||u-u^{n+1}||_{X}^2 
+\frac{1}{2\rho}||p- p^{n+1}||_{M_S}^2 +\frac{1}{2\rho}||p^n- p^{n+1}||_{M_S}^2 \\ 
-\frac{1}{2\rho}||p- p^n||_{M_S}^2 \le \frac{c_u\vartheta}{2}\delta_1||u-u^{n+1}||_{X}^2  
+\frac{1}{\delta_1}\frac{c_u\vartheta}{2}||u-u^n||_{X}^2 \\
+\frac{\delta_2\gamma}{2\eta}||p^{n+1}-p^n||_{M_S}^2 
+\frac{\gamma}{2\delta_2}||u-u^{n+1}||_{X}^2 
\end{array}
\]
for any $\delta_1,\;\delta_2>0$. 
Finally, we have
\[
\begin{array}{l}
\left(\frac{\alpha}{2}-\delta_1\frac{c_u\vartheta}{2}-\frac{\gamma}{2\delta_2}\right)
||u-u^{n+1}||_{X}^2 
+\frac{1}{2\rho}||p- p^{n+1}||_{M_S}^2 \\
+\left(\frac{1}{2\rho}-\frac{\delta_2\gamma}{2\eta}\right)||p^n- p^{n+1}||_{M_S}^2
 \le \frac{1}{\delta_1}\frac{c_u\vartheta}{2}||u-u^n||_{X}^2
+\frac{1}{2\rho}||p- p^n||_{M_S}^2
\end{array}
\]
for any $\delta_1,\;\delta_2>0$.
For $\delta_2=\frac{\eta}{\gamma}\left(\frac{1}{\rho }-\varepsilon\right)$, $0\le \varepsilon<\frac{1}{\rho}$, we get 
\[
\begin{array}{l}
\left(\alpha -\frac{\gamma^2\rho}{\eta}\frac{1}{1-\rho\varepsilon}
-\delta_1c_u\vartheta\right)
||u-u^{n+1}||_{X}^2 
+\frac{1}{\rho}||p- p^{n+1}||_{M_S}^2 \\
+\varepsilon||p^n- p^{n+1}||_{M_S}^2\le \frac{1}{\delta_1}c_u\vartheta||u-u^n||_{X}^2
+\frac{1}{\rho}||p- p^n||_{M_S}^2
\end{array}
\]
Therefore, for $0<\delta_1<\frac{\alpha-\frac{\gamma^2\rho}{\eta}\frac{1}{1-\rho\varepsilon}}{c_u\vartheta}$ and  $\alpha -\frac{\gamma^2\rho}{\eta}\frac{1}{1-\rho\varepsilon}>0$, we have
\begin{equation}\label{errestend}
\begin{array}{l}
||u-u^{n+1}||_{X}^2 
+\frac{1}{\rho(\alpha -\frac{\gamma^2\rho}{\eta}\frac{1}{1-\rho\varepsilon}
-\delta_1c_u\vartheta)}||p- p^{n+1}||_{M_S}^2 \\
+\frac{\varepsilon}{\alpha -\frac{\gamma^2\rho}{\eta}\frac{1}{1-\rho\varepsilon}
-\delta_1c_u\vartheta}||p^n- p^{n+1}||_{M_S}^2 \\ \le \frac{c_u\vartheta}{\delta_1(\alpha -
\frac{\gamma^2\rho}{\eta}\frac{1}{1-\rho\varepsilon}
-\delta_1c_u\vartheta)}||u-u^n||_{X}^2 \\
+\frac{1}{\rho(\alpha -\frac{\gamma^2\rho}{\eta}\frac{1}{1-\rho\varepsilon}
-\delta_1c_u\vartheta)}||p- p^n||_{M_S}^2
\end{array}
\end{equation}
The minimum of the function
\[
f(\delta_1)=\frac{c_u\vartheta}{\delta_1(\alpha -
\frac{\gamma^2\rho}{\eta}\frac{1}{1-\rho\varepsilon}
-\delta_1c_u\vartheta)}
\]
is reached at 
\[
\hat \delta_1=\frac{\alpha -\frac{\gamma^2\rho}{\eta}\frac{1}{1-\rho\varepsilon}}
{2c_u\vartheta}
\]
and we have
\[
f(\delta_1)\ge C_{u\varepsilon}^2\equiv\left(\frac{2c_u\vartheta}{\alpha -\frac{\gamma^2\rho}{\eta}\frac{1}{1-\rho\varepsilon}}\right)^2
\mbox{ for }\delta_1<\frac{\alpha -\frac{\gamma^2\rho}{\eta}\frac{1}{1-\rho\varepsilon}}{c_u\vartheta}
\]
Under the condition $\alpha-\frac{\gamma^2\rho}{\eta}\frac{1}{1-\rho\varepsilon}>0$ we get that $C_{u\varepsilon}<1$ is equivalent
with 
\begin{equation}\label{c1end}
\begin{array}{l}
0<\rho<\frac{\eta}{\gamma^2}\left(1-\rho\varepsilon\right)\left(\alpha-
2c_u\vartheta\right) 
\end{array}
\end{equation}
Condition $\alpha-\frac{\gamma^2\rho}{\eta}\frac{1}{1-\rho\varepsilon}>0$ is equivalent with
\begin{equation}\label{c2end}
\rho<\frac{\eta}{\gamma^2}\left(1-\rho\varepsilon\right)\alpha
\end{equation}
and therefore if condition (\ref{c1end}) is satisfied, then (\ref{c2end}) is satisfied, too.
We see that if (\ref{cond1end}) holds, then (\ref{c1end}) holds for $\varepsilon=0$, and moreover, there exists $0<\varepsilon<\frac{1}{\rho}$
such that (\ref{c1end}) holds.

With such a $\varepsilon\ne 0$ and taking $\delta_1=\hat \delta_1$ in (\ref{errestend}), we get
\begin{equation}\label{restend}
\begin{array}{l} 
||u-u^{n+1}||_{X}^2 +C_{p\varepsilon}^2||p- p^{n+1}||_{M_S}^2 
+C_\epsilon^2||p^n- p^{n+1}||_{M_S}^2 \\
\le C_{u\varepsilon}^2||u-u^n||_{X}^2 +C_{p\varepsilon}^2||p- p^n||_{M_S}^2
\end{array}
\end{equation}
where
\begin{equation}\label{cpend}
C_{p\varepsilon}=\left(\frac{2}{\rho(\alpha -\frac{\rho\gamma^2}{\eta}
\frac{1}{1-\rho\varepsilon})}\right)^{1/2},\;
C_\varepsilon=\left(\frac{2\varepsilon}{\alpha -\frac{\rho\gamma^2}{\eta}
\frac{1}{1-\rho\varepsilon}}\right)^{1/2}. 
\end{equation}
From (\ref{restend}), for an $N\ge 1$, we have
\[
\begin{array}{l} 
||u-u^{N+1}||_{X}^2+
(1-C_{u\varepsilon}^2)\sum_{n=1}^N ||u-u^n||_{X}^2 \\
+C_\epsilon^2\sum_{n=0}^N ||p^n- p^{n+1}||_{M_S}^2
+C_{p\varepsilon}^2||p- p^{N+1}||_{M_S}^2 \\
\le C_{u\varepsilon}^2 ||u-u^0||_{X}^2+C_{p\varepsilon}^2||p- p^0||_{M_S}^2
\end{array}
\]
Therefore, we conclude that if condition (\ref{cond1end}) holds, then 
$u^n\to u$ in $X$ and $||p^n- p^{n+1}||_{M_S}\to 0$ in $M$, as $n\to\infty$, and the sequence of $p_n$, $n\ge 1$, is bounded in $M$.
In what follows, reasoning similarly to that of the proof of Corollary 3.1 of \cite{lb23}, we obtain that the conclusion of point a) of the statement of the theorem is true.

b) Now, we will assume that ${\cal X}=X$, $X\ni v \mapsto \langle\Phi(v),q\rangle$ linear, for all $q\in {\cal M}$, and use the inf-sup condition (\ref{is}).
From (\ref{spaq}) and (\ref{spaqu}), for any $v\in X$, we get
\[
\langle F'(u)-F'(u^{n+1}),v\rangle +\langle (Gu)(u)-(Gu^n)(u^{n+1}),v\rangle  +\langle\Phi(v),p-p^n\rangle = 0
\]
or
\[
\begin{array}{l}
\langle F'(u)-F'(u^{n+1}),v\rangle +\langle (Gu)(u-u^{n+1}),v\rangle  
-\langle (Gu^n-Gu)(u^{n+1}-u),v\rangle \\ +\langle (Gu-Gu^n)(u),v\rangle 
+\langle\Phi(v),p-p^n\rangle = 0 
\end{array}
\]
In view of (\ref{is}), (\ref{spineq}), (\ref{cdu}) and (\ref{lv}), we get
\[
\begin{array}{l}

\mu||p-p^n||_{M}\le \beta||u^{n+1}-u||_{X} 
 +d_u||u^{n+1}-u||_{X}+c_u\vartheta||u^n-u||_{X} \\
+\vartheta||u^n-u||_{X}||u^{n+1}-u||_{X} 
\end{array}
\]
Therefore, we have
\[
\begin{array}{l}
\mu||p-p^n||_{M}\le (\beta+d_u)||u^{n+1}-u||_{X} 
+c_u\vartheta||u^n-u||_{X} \\
+\vartheta||u^n-u||_{X}||u^{n+1}-u||_{X} 
\end{array}
\]
In view of item a), we get that if (\ref{cond1end}) holds, there exists an $\hat N>0$ such that
$||u^n-u||_{X} \le 2(\beta+d_u)^{1/2}\frac{c_u^{1/2}}{\vartheta^{1/2}}$
for any $n\ge \hat N$. It follows from the above equation that
\[
\begin{array}{l}
\mu||p-p^n||_{M}\le (\beta+d_u)||u^{n+1}-u||_{X} +c_u\vartheta||u^n-u||_{X} \\
+2(\beta+d_u)^{1/2}c_u^{1/2}\vartheta^{1/2}||u^n-u||_{X}^{1/2}||u^{n+1}-u||_{X}^{1/2} \\
\le \left[(\beta+d_u)^2+c_u^2\vartheta^2+2(\beta+d_u)c_u\vartheta\right]^{1/2} \\
\cdot\left[||u^{n+1}-u||_{X}^2+||u^n-u||_{X}^2+2||u^n-u||_{X}
||u^{n+1}-u||_{X}\right]^{1/2} \\
=\left(\beta+d_u+c_u\vartheta\right)\left(||u^{n+1}-u||_{X}+||u^n-u||_{X}\right)
\end{array}
\]
for any $n\ge \hat N$, and using (\ref{sssend}), we have
\[
\begin{array}{l}
||p-p^n||_{M_S}^2\le
\frac{2\sigma}{\mu^2}\left(\beta+d_u+c_u\vartheta\right)^2\left(||u^{n+1}-u||_{X}^2
+||u^n-u||_{X}^2\right)
\end{array}
\]
or, writing
\begin{equation}\label{cfend}
C_f=\frac{(2\sigma)^{1/2}}{\mu}\left(\beta+d_u+c_u\vartheta\right) 
\end{equation}
we have
\begin{equation}\label{puend}
||p-p^n||_{M_S}^2\le C_f^2\left(||u^n-u||_{X}^2 +||u^{n+1}-u||_{X}^2\right)
\end{equation}
for any $n\ge \hat N$.
As we said above, if equation (\ref{cond1end}) holds, then (\ref{c1end}) holds for 
$\varepsilon=0$, and therefore (\ref{restend}) holds, too, for 
$\varepsilon=0$. Taking $\varepsilon=0$, equation (\ref{restend}) becomes
\begin{equation}\label{rest0end}
\begin{array}{l} 
||u-u^{n+1}||_{X}^2 +C_{p}^2||p- p^{n+1}||_{M_S}^2 
 \\
\le C_{u}^2||u-u^n||_{X}^2 +C_{p}^2||p- p^n||_{M_S}^2
\end{array}
\end{equation}
where
\begin{equation}\label{cp0end}
C_u=\frac{2c_u\vartheta}{\alpha -\frac{\rho\gamma^2}{\eta}},\;C_{p}=\left(\frac{2}{\rho(\alpha -\frac{\rho\gamma^2}{\eta})}\right)^{1/2}
\end{equation}
Combining (\ref{puend}) with (\ref{rest0end}), we have
\[
\begin{array}{l}
(1-\delta C_f^2)||u-u^{n+1}||_{X}^2 +C_p^2||p- p^{n+1}||_{M_S}^2 \\
\le (C_u^2+\delta C_f^2)||u-u^n||_{X}^2 +(C_p^2-\delta)||p- p^n||_{M_S}^2
\end{array}
\]
for any $n\ge \hat N$ and $\delta>0$. We write this equation as
\[
\begin{array}{l}
A(\delta)||u-u^{n+1}||_{X}^2 +B||p- p^{n+1}||_{M_S}^2 
\le C(\delta)||u-u^n||_{X}^2 +D(\delta)||p- p^n||_{M_S}^2
\end{array}
\]
where
\[
A(\delta)=1-\delta C_f^2,\;\;\;
B=C_p^2,\;\;\;
C(\delta)=C_u^2+\delta C_f^2\;\; \mbox{ and }\;\;
D(\delta)=C_p^2-\delta
\]
If 
\[
\delta<\frac{1}{C_f^2}
\]
we write the above inequality as
\[
\begin{array}{l}
A(\delta)||u-u^{n+1}||_{X}^2 +B||p- p^{n+1}||_{M_S}^2 \\
\le \frac{C(\delta)}{A(\delta)}A(\delta)||u-u^n||_{X}^2 
+\frac{D(\delta)}{B}B||p- p^n||_{M_S}^2
\end{array}
\]
and therefore,
\begin{equation}\label{ecc1end}
\begin{array}{l}
A(\delta)||u-u^{n+1}||_{X}^2 +B||p- p^{n+1}||_{M_S}^2 \\
\le \max\left\{\frac{C(\delta)}{A(\delta)},\frac{D(\delta)}{B}\right\}
\left(A(\delta)||u-u^n||_{X}^2 
+B||p- p^n||_{M_S}^2\right)
\end{array}
\end{equation}
for $n\ge \hat N$. We have
\[
\begin{array}{l}
\frac{C(\delta)}{A(\delta)}\left\{
\begin{array}{l}
\mbox{is an increasing function on }\delta\in(0,\frac{1}{C_f^2})\\
= C_u^2\mbox{ for }\delta=0 \\
=\infty\mbox{ for }\delta =\frac{1}{C_f^2}
\end{array}
\right. \\
\frac{D(\delta)}{B}\left\{
\begin{array}{l}
\mbox{is an decreasing function on }\delta\in(0,C_p^2) \\
= 1 \mbox{ for }\delta=0\\
= 0 \mbox{ for }\delta= C_p^2
\end{array}
\right.
\end{array}
\]
Consequently, if $C_u^2<1$ equation 
\begin{equation}\label{ecuend1}
\frac{C(\delta)}{A(\delta)}=\frac{D(\delta)}{B}
\end{equation}
has a unique solution $\hat\delta\in(0,\min(C_p^2,\frac{1}{C_f^2}))$,
\begin{equation}\label{eqq1end}
\begin{array}{l}
\hat\delta=
\arg\min_{\delta\in(0,\min(C_p^2,\frac{1}{C_f^2}))}\max\left\{\frac{C(\delta)}{A(\delta)},\frac{D(\delta)}{B}
\right\} 
\end{array}
\end{equation}
and
\begin{equation}\label{eqq2end}
\begin{array}{l}
\max\left\{\frac{C(\hat\delta)}{A(\hat\delta)},\frac{D(\hat\delta)}{B}\right\}<1 
\end{array}
\end{equation}
Equation (\ref{ecuend1}) reads
\begin{equation}\label{eqq3end}
\begin{array}{l}
\delta^2C_f^2 -\delta(1+2C_f^2C_p^2)+C_p^2(1-C_u^2)=0
\end{array}
\end{equation}
In view of the assumption $C_u^2<1$, the discriminant is
\[
(1+2C_f^2C_p^2)^2-4C_f^2C_p^2(1-Cu^2) \ge 1+4C_f^4C_p^4> 0
\]
and, taking into account the sign of the coefficients, we can conclude that the equation (\ref{eqq3end}) has two positive solutions. Taking $\delta=\frac{1}{C_f^2}$ in the expression of the equation, we get the value $-C_p^2(1+C_u^2)<0$
i.e., $\frac{1}{C_f^2}$ lies between the two solutions. Also, taking $\delta=C_p^2$ in the expression of the equation, we get the value $-C_p^2(C_f^2C_p^2+C_u^2)<0$, and therefore, $C_p^2$ lies between the two solutions, too.
Therefore, $\hat\delta$ is the smallest solution of equation (\ref{eqq3end}),
\begin{equation}\label{tildend}
\hat\delta=\frac{1+2C_f^2C_p^2-\left\{(1+2C_f^2C_p^2)^2-
4C_f^2C_p^2(1-Cu^2)\right\}^{1/2}}{2C_f^2}
\end{equation}
and
\begin{equation}\label{rateend}
\begin{array}{l}
1>\min_{\delta\in(0,\min(C_p^2,\frac{1}{C_f^2}))}\max\left\{\frac{C(\delta)}{A(\delta)},\frac{D(\delta)}{B}\right\} \\
 =\max\left\{\frac{C(\hat\delta)}{A(\hat\delta)},\frac{D(\hat\delta)}{B}\right\} 
=\frac{C(\hat\delta)}{A(\hat\delta)}=\frac{D(\hat\delta)}{B} \\ =
1-\frac{1+2C_f^2C_p^2-\left\{(1+2C_f^2C_p^2)^2-
4C_f^2C_p^2(1-Cu^2)\right\}^{1/2}}{2C_f^2C_p^2} \\
=\frac{-1+\left\{(1+2C_f^2C_p^2)^2-
4C_f^2C_p^2(1-Cu^2)\right\}^{1/2}}{2C_f^2C_p^2}
\end{array}
\end{equation}
In view of (\ref{ecc1end}), we have
\begin{equation}\label{ecc2end}
\begin{array}{l}
||u-u^n||_{X}^2 +||p- p^n||_{M_S}^2 \\
\le \frac{\max\left\{A(\hat\delta),B\right\}}{\min\left\{A(\hat\delta),B\right\}}
\left[\max\left\{\frac{C(\hat\delta)}{A(\hat\delta)},\frac{D(\hat\delta)}{B}\right\}\right]^{\hat N-n} \\
\cdot\left(||u-u^{\hat N}||_{X}^2 
+||p- p^{\hat N}||_{M_S}^2\right)
\end{array}
\end{equation}
for any $n> \hat N$. 
Noting that the condition above used $C_u^2<1$ is equivalent to condition 
(\ref{cond1end}), the item b) in the statement of the theorem follows from (\ref{ecc2end}).

\end{proof}

\begin{proof}[Proof of Theorem \ref{thah1}]
a) From (\ref{spaq}) and (\ref{ahuaq}), we get
\[
\begin{array}{l}
\langle S_X(u)-S_X(u^{n+1}),u-u^{n+1}\rangle 
\le \langle S_X(u)-S_X(u^{n}),u-u^{n+1}\rangle \\
-\rho_X\left[\langle F'(u)-F'(u^{n}),u-u^{n+1}\rangle 
+\langle (Gu)(u)-(Gu^n)(u^{n+1}),u-u^{n+1}\rangle \right. \\ \left.
+\langle\Phi(u)-\Phi(u^{n+1}),p-p^n\rangle\right]
\end{array}
\]
or
\[
\begin{array}{l}
||u-u^{n+1}||^2_{X_S}-(u-u^{n},u-u^{n+1})_{X_S} \\ \le
\rho_X\left[\langle F'(u)-F'(u^{n}),u^{n+1}-u\rangle \right. \\ \left.
+\langle (Gu)(u)-(Gu^n)(u^{n+1}),u^{n+1}-u\rangle 
+\langle\Phi(u)-\Phi(u^{n+1}),p^n-p\rangle\right]
\end{array}
\]
and, we can write,
\[
\begin{array}{l}
||u-u^{n+1}||^2_{X_S} +||u^n-u^{n+1}||^2_{X_S}-||u-u^{n}||^2_{X_S} \\ \le
2\rho_X\left[-\langle F'(u^{n+1})-F'(u),u^{n+1}-u\rangle \right. \\ \left.
+\langle F'(u^{n+1})-F'(u^{n}),u^{n+1}-u\rangle
 \right. \\ \left.
+\langle (Gu-Gu^n)(u)-(Gu^n)(u^{n+1}-u),u^{n+1}-u\rangle \right. \\ \left.
+\langle\Phi(u)-\Phi(u^{n+1}),p^n-p\rangle\right]
\end{array}
\]
Therefore, in view of (\ref{spineq}), (\ref{lv}), (\ref{prog}) and (\ref{cdu}), we get
\begin{equation}\label{eru}
\begin{array}{l}
||u-u^{n+1}||^2_{X_S} +||u^n-u^{n+1}||^2_{X_S}-||u-u^{n}||^2_{X_S} \\ \le
2\rho_X\left[-\frac{\alpha}{2}||u-u^{n+1}||_{X}^2  
+\beta||u^{n+1}-u^n||_{X}||u-u^{n+1}||_{X}  \right. \\ \left.
+\vartheta c_u||u-u^n||_{X}||u^n-u^{n+1}||_{X}   
+\langle\Phi(u)-\Phi(u^{n+1}),p^n-p\rangle\right]
\end{array}
\end{equation}
for any $n\ge 0$.

With a similar proof to that of (\ref{in2end}), 
using (\ref{spaq}) and (\ref{ahuaq}), we get
\begin{equation}\label{spe1}
\begin{array}{l}
||p^{n+1}-p||_{M_S}^2+ ||p^{n+1}-p^n||_{M_S}^2-||p^n-p||_{M_S}^2  \\
\le 2\rho_M\langle \Phi(u^{n+1})-\Phi(u),p^{n+1}-p\rangle 
\end{array}
\end{equation}
for any $n\ge 0$.

From (\ref{eru}), (\ref{spe1}) and (\ref{lip}), we get
\[
\begin{array}{l}
\frac{1}{2\rho_X}\left[||u-u^{n+1}||^2_{X_S} +||u^n-u^{n+1}||^2_{X_S}-||u-u^{n}||^2_{X_S}
\right] \\ 
+\frac{1}{2\rho_M}\left[||p^{n+1}-p||_{M_S}^2+ ||p^{n+1}-p^n||_{M_S}^2-||p^n-p||_{M_S}^2 
\right] \\
\le
-\frac{\alpha}{2}||u-u^{n+1}||_{X}^2+\beta||u^{n+1}-u^n||_{X}||u-u^{n+1}||_{X} \\ 
+\vartheta c_u||u-u^n||_{X}||u^n-u^{n+1}||_{X}  
+\gamma||u^{n+1}-u||_X||p^{n+1}-p^n||_M
\end{array}
\]
and therefore, using (\ref{ahss}), we have
\[
\begin{array}{l}
\frac{1}{2\rho_X}\left[||u-u^{n+1}||^2_{X_S} +\eta_X||u^n-u^{n+1}||^2_{X}-||u-u^{n}||^2_{X_S}\right] \\ 
+\frac{1}{2\rho_M}\left[||p^{n+1}-p||_{M_S}^2+ \eta_M||p^{n+1}-p^n||_{M}^2-||p^n-p||_{M_S}^2 \right] \\
 \le -\frac{\alpha}{2}||u-u^{n+1}||_{X}^2+\frac{\beta\delta_1}{2}||u^{n+1}-u^n||_{X}^2
+\frac{\beta}{2\delta_1}||u-u^{n+1}||_{X}^2 \\ 
+\frac{\vartheta c_u}{2\delta_2}||u-u^n||_{X}^2 +\frac{\vartheta c_u\delta_2}{2}||u^n-u^{n+1}||_{X}^2 \\ 
+\frac{\gamma}{2\delta_3}||u^{n+1}-u||_X^2+ \frac{\gamma\delta_3}{2}||p^{n+1}-p^n||_M^2 
\end{array}
\]
or
\begin{equation}\label{cond123}
\begin{array}{l}
\frac{1}{\rho_X}\left[||u-u^{n+1}||^2_{X_S} -||u-u^{n}||^2_{X_S}\right]  
+\frac{1}{\rho_M}\left[||p^{n+1}-p||_{M_S}^2 \right. \\ \left. -||p^n-p||_{M_S}^2 \right] 
+\left(\frac{\eta_X}{\rho_X}-\beta\delta_1-\vartheta c_u\delta_2\right)||u^n-u^{n+1}||^2_{X} \\
+\left( \frac{\eta_M}{\rho_{M}}- \gamma\delta_3\right)||p^{n+1}-p^n||_{M}^2 \\ 
+\left(\alpha-\frac{\beta}{\delta_1}- \frac{\gamma}{\delta_3} \right)||u-u^{n+1}||_{X}^2  \le \frac{\vartheta c_u}{\delta_2}||u-u^n||_{X}^2 
\end{array}
\end{equation}
for any $n\ge 0$ and $\delta_1,\delta_2,\delta_3>0$. We see that if condition (\ref{conc123}) holds,
then, there exist $\delta_1=\delta_2=\delta_3$ such that
\[
\begin{array}{l}
\frac{\eta_X}{\rho_X}>\beta\delta_1+\vartheta c_u\delta_2,\;
 \frac{\eta_M}{\rho_M}> \gamma\delta_3  \mbox{ and }
\alpha>\frac{\beta}{\delta_1}+ \frac{\vartheta c_u}{\delta_2}+\frac{\gamma}{\delta_3}

\end{array}
\]
i.e. there exist $\delta_1,\delta_2,\delta_3>0$ such that the coefficients of 
$||u^n-u^{n+1}||^2_{X}$ and $||p^n-p^{n+1}||^2_{M}$ are positive and the coefficient of 
$||u-u^{n+1}||^2_{X}$ is greater than $||u-u^n||^2_{X}$.
By choosing such values for $\delta_1,\delta_2$ and $\delta_3$ and summing the equations 
(\ref{cond123}) from $n=0$ to $n=N>0$, we obtain
\[
\begin{array}{l}
\frac{1}{\rho_X}||u-u^{N+1}||^2_{X_S} +\frac{1}{\rho_M}||p^{N+1}-p||_{M_S}^2  \\
+\sum_{n=0}^N\left(\frac{\eta_X}{\rho_X}-\beta\delta_1-\vartheta c_u\delta_2\right)||u^n-u^{n+1}||^2_{X} \\
+\sum_{n=0}^N\left( \frac{\eta_M}{\rho_M}- \gamma\delta_3\right)||p^{n+1}-p^n||_{M}^2 
+\left(\alpha-\frac{\beta}{\delta_1}- \frac{\gamma}{\delta_3} \right)||u-u^{N+1}||_{X}^2 \\ 
+\sum_{n=1}^N\left(\alpha-\frac{\beta}{\delta_1}-\frac{\vartheta c_u}{\delta_2}- \frac{\gamma}{\delta_3} \right)||u-u^{n}||_{X}^2 \\
 \le \frac{\vartheta c_u}{\delta_2}||u-u^0||_{X}^2 
+\frac{1}{\rho_X}||u-u^{0}||^2_{X_S}+\frac{1}{\rho_M}||p^0-p||_{M_S}^2
\end{array}
\]
Therefore, we conclude that if condition (\ref{conc123}) holds, then 
$u^n\to u$ in $X$ and $||p^n- p^{n+1}||_M\to 0$ in $M$, as $n\to\infty$, and the sequence of $p_n$, $n\ge 1$, is bounded in $M$.
Now, as in the proof of item a) of Theorem \ref{th1end}, by reasoning similarly to that of the proof of Corollary 3.1 of \cite{lb23}, we get that the conclusion of item a) in the statement of the theorem holds.

b) We assume that ${\cal X}=X$, $X\ni v \mapsto \langle\Phi(v),q\rangle$ linear, for all $q\in {\cal M}$, and the inf-sup condition (\ref{is}) holds.
From (\ref{spaq}) and (\ref{ahuaq}), we get
\[
\begin{array}{l}
\langle S_X(u^{n+1}-u),v\rangle = \langle S_X(u^{n}-u),v\rangle \\ 
-\rho_X\left[\langle F'(u^{n})-F'(u),v\rangle +\langle (Gu^n)(u^{n+1})-(Gu)(u),v\rangle 
\right. \\ \left.+\langle\Phi(v),p^n-p\rangle \right] \mbox{ for any }v\in X
\end{array}
\]
Therefore, using (\ref{is}), we have
\[
\begin{array}{l}
\mu||p^n-p||_M\le \sup_{v\in X}\frac{\langle \Phi (v),p^n-p\rangle}{||v||_X} \\

=\sup_{v\in X}\left\{\langle S_X(u^{n+1}-u^n),v\rangle
+\rho_X\left[\langle F'(u^{n})-F'(u),v\rangle \right.\right. \\ \left.\left. +\langle (Gu^n)(u^{n+1})-(Gu)(u),v\rangle\right] \right\}/{||v||_X} \\ 

\le ||u^{n+1}-u^n||_{X_S}+\rho_X\left[||F'(u^{n})-F'(u)||_{X'} \right.\\
\left. +||(Gu^n)(u^{n+1})-(Gu)(u)||_{X'}\right]
\end{array}
\]

Since $(Gu^n)(u^{n+1})-(Gu)(u)= (Gu^n-Gu)(u^{n+1}-u)-(Gu)(u-u^{n+1})+(Gu^n-Gu)(u)$, 
in view of (\ref{cdu}), (\ref{lv}) and (\ref{spineq}), we get from the above equation,
\[
\begin{array}{l}
\mu||p^n-p||_M\le ||u^{n+1}-u^n||_{X_S}+ \beta||u^n-u||_X \\ + \vartheta
\left(||u^n-u||_X||u^{n+1}-u||_X +d_u||u^{n+1}-u||_X+c_u||u^n-u||_X\right)
\end{array}
\]
and, in view of (\ref{ahss}), we have,
\[
\begin{array}{l}
\mu||p^n-p||_M\le \sigma_X^{1/2}||u^{n+1}-u^n||_{X}+ \rho_X\beta||u^n-u||_X \\ + 
\rho_X\vartheta
\left(\frac{1}{2\delta_4}||u^n-u||_X^2+\frac{\delta_4}{2}||u^{n+1}-u||_X^2 +d_u||u^{n+1}-u||_X \right. \\ \left.+c_u||u^n-u||_X\right)
\end{array}
\]
for any $\delta_4>0$. We know from item a) that $u^n\to u$, as $n\to\infty$ and therefore there is an $\hat N>0$ such that $||u^n-u||_X \le 1$ if $n\ge \hat N$. Consequently, it follows from the above equation that
\[
\begin{array}{l}
\mu||p^n-p||_M\le \sigma_X^{1/2}||u^{n+1}-u^n||_{X} \\ + 

\rho_X\left[\beta+\vartheta\left(\frac{1}{2\delta_4}+c_u\right)\right]||u^n-u||_X
+\rho_X\vartheta\left(\frac{\delta_4}{2}+d_u\right)||u^{n+1}-u||_X
\end{array}
\]
for any $\delta_4>0$, and therefore, using (\ref{ahss}), we get
\begin{equation}\label{mpnp}
\begin{array}{l}
\frac{\mu^2}{\sigma_M}||p^n-p||_{M_S}^2\le 3\sigma_X||u^{n+1}-u^n||_{X}^2 \\ + 

3\rho_X^2\left[\beta+\vartheta\left(\frac{1}{2\delta_4}+c_u\right)\right]^2||u^n-u||_X^2 
\\ +3 \rho_X^2\vartheta^2\left(\frac{\delta_4}{2}+d_u\right)^2||u^{n+1}-u||_X^2
\end{array}
\end{equation}
for any $n\ge\hat N$ and $\delta_4>0$.

Now, using (\ref{ahss}) again, we get from (\ref{cond123})
\[
\begin{array}{l}
\frac{\eta_X}{\rho_X}||u-u^{n+1}||^2_{X} -\frac{\sigma_X}{\rho_X}||u-u^{n}||^2_{X}  
+\frac{1}{\rho_{M}}||p^{n+1}-p||_{M_S}^2-\frac{1}{\rho_{M}}||p^n-p||_{M_S}^2  \\
+\left(\frac{\eta_X}{\rho_X}-\beta\delta_1-\vartheta c_u\delta_2\right)||u^n-u^{n+1}||^2_{X} 
+\left(\frac{\eta_M}{\rho_M}- \gamma\delta_3\right)||p^{n+1}-p^n||_{M}^2 \\
+\left(\alpha-\frac{\beta}{\delta_1}- \frac{\gamma}{\delta_3} \right)||u-u^{n+1}||_{X}^2  \le \frac{\vartheta c_u}{\delta_2}||u-u^n||_{X}^2 
\end{array}
\]
i.e.,
\begin{equation}\label{cond1234}
\begin{array}{l}
\left(\frac{\eta_X}{\rho_X}+\alpha-\frac{\beta}{\delta_1}- \frac{\gamma}{\delta_3} \right)||u-u^{n+1}||^2_{X}+\frac{1}{\rho_{M}}||p^{n+1}-p||_{M_S}^2 \\
+\left(\frac{\eta_X}{\rho_X}-\beta\delta_1-\vartheta c_u\delta_2\right)||u^n-u^{n+1}||^2_{X} \\
+\left(\frac{\eta_M}{\rho_M}- \gamma\delta_3\right)||p^{n+1}-p^n||_{M}^2 
\le \left(\frac{\sigma_X}{\rho_X}+\frac{\vartheta c_u}{\delta_2}\right)||u-u^{n}||^2_{X}
\\ +\left(\frac{1}{\rho_M}-\varepsilon\right)||p^n-p||_{M_S}^2 
+\varepsilon||p^n-p||_{M_S}^2
\end{array}
\end{equation}
for any $n\ge 0$ and $\delta_1,\delta_2,\delta_3$, $\varepsilon>0$. Now, from (\ref{mpnp}) and 
(\ref{cond1234}), we get
\begin{equation}\label{ecfin}
\begin{array}{l}
\left(\frac{\eta_X}{\rho_X}+\alpha-\frac{\beta}{\delta_1}- \frac{\gamma}{\delta_3} 
-\rho_X^2\frac{3\varepsilon\vartheta^2\sigma_M}{\mu^2}\left(\frac{\delta_4}{2}+d_u\right)^2
\right) ||u-u^{n+1}||^2_{X} \\
+\left(\frac{\eta_X}{\rho_X}-\beta\delta_1-\vartheta c_u\delta_2
-\frac{3\varepsilon\sigma_X\sigma_M}{\mu^2}\right)||u^n-u^{n+1}||^2_{X} \\
+\frac{1}{\rho_M}||p^{n+1}-p||_{M_S}^2 
+\left(\frac{\eta_M}{\rho_M}- \gamma\delta_3\right)||p^{n+1}-p^n||_{M_S}^2 \\
\le \left(\frac{\sigma_X}{\rho_X}+\frac{\vartheta c_u}{\delta_2}
+\rho_X^2\frac{3\varepsilon\sigma_M}{\mu^2}\left[\beta+\vartheta\left(\frac{1}{2\delta_4}+c_u\right)\right]^2\right) \\ \cdot||u-u^{n}||^2_{X} 
+\left(\frac{1}{\rho_M}-\varepsilon\right)||p^n-p||_{M_S}^2 

\end{array}
\end{equation}
for any $n\ge\hat N$ and $\delta_1,\delta_2,\delta_3, \delta_4$, $\varepsilon>0$. For
\begin{equation}\label{rd1d3}
\begin{array}{l}
\delta_1=\delta_2=\delta,\; \delta_3=\frac{\eta_M}{\rho_M\gamma} \mbox{ and }\delta_4=1
\end{array}
\end{equation}
equation (\ref{ecfin}) reads
\begin{equation}\label{rd2d4e}
\begin{array}{l}
\left(\frac{\eta_X}{\rho_X}+\alpha-\frac{\beta}{\delta}
- \frac{\rho_M\gamma^2}{\eta_M} 
-\rho_X^2\frac{3\varepsilon\vartheta^2\sigma_M}{\mu^2}
\left(\frac{1}{2}+d_u\right)^2\right)  ||u-u^{n+1}||^2_{X} \\ 
+\frac{1}{\rho_M}||p^{n+1}-p||_{M_S}^2 

+\left(-{\delta}\left(\beta+\vartheta c_u\right)+\frac{\eta_X}{\rho_X} \right. \\ \left.
-\frac{3\varepsilon\sigma_X\sigma_M}{\mu^2}\right)||u^n-u^{n+1}||^2_{X} \\

\le \left(\frac{\sigma_X}{\rho_X}+\frac{\vartheta c_u}{\delta}
+\rho_X^2\frac{3\varepsilon\sigma_M}{\mu^2}\left[\beta+\vartheta\left(
\frac{1}{2}
+c_u\right)\right]^2\right)||u-u^{n}||^2_{X} \\
+\left(\frac{1}{\rho_M}-\varepsilon\right)||p^n-p||_{M_S}^2
\end{array}
\end{equation}
for any $\delta>0$ and $n\ge\hat N$. Let us denote the coefficients of the above equation by $A(\varepsilon,\delta),\;B,\;
C(\varepsilon,\delta),\;D(\varepsilon)$ and $E(\varepsilon,\delta)$ as in equation 
(\ref{eabcdr}),
and using this, equation (\ref{rd2d4e}) is written as
\begin{equation}\label{eqc}
\begin{array}{l}
A(\varepsilon,\delta)||u-u^{n+1}||^2_{X} +B||p^{n+1}-p||_{M_S}^2 
 \\ +E(\varepsilon,\delta)||u^n-u^{n+1}||^2_{X} \\ \le C(\varepsilon,\delta)||u-u^{n}||^2_{X}
+D(\varepsilon)||p^{n}-p||_{M_S}^2
\end{array}
\end{equation}
Now, we see that $A(\varepsilon,\delta)>0$ if
\begin{equation}\label{condae}
\begin{array}{l}
0<\varepsilon<\varepsilon_A\equiv\frac{\frac{\eta_X}{\rho_X}+\alpha-\frac{\beta}{\delta}- \frac{\rho_M\gamma^2}{\eta_M}}{3\rho_X^2\frac{\vartheta^2\sigma_M}{\mu^2}\left(\frac{1}{2}+d_u\right)^2},
\end{array}
\end{equation}
and
\begin{equation}\label{condad}
\begin{array}{l}
\frac{\beta}{\frac{\eta_X}{\rho_X}+\alpha- \frac{\rho_M\gamma^2}{\eta_M}}<\delta,\;  
\frac{\eta_X}{\rho_X}+\alpha- \frac{\rho_M\gamma^2}{\eta_M}>0.
\end{array}
\end{equation}
Under condition (\ref{condae})-(\ref{condad}), we have
\begin{equation}\label{acbde}
\begin{array}{l}
\frac{C(\varepsilon,\delta)}{A(\varepsilon,\delta)}\left\{
\begin{array}{l}
\mbox{is an increasing function of }\varepsilon\in\left(0,\varepsilon_A
\right)\\
= \frac{\frac{\sigma_X}{\rho_X}+
\frac{\vartheta c_u}{\delta}}{\frac{\eta_X}{\rho_X}+\alpha-\frac{\beta}{\delta}
- \frac{\rho_M\gamma^2}{\eta_M}}\mbox{ for }\varepsilon=0 \\
\to\infty\mbox{ as }\varepsilon \nearrow \varepsilon_A
\end{array}
\right. \\
\frac{D(\varepsilon)}{B}\left\{
\begin{array}{l}
\mbox{is a decreasing function of }\varepsilon\in(0,\frac{1}{\rho_M}) \\
= 1 \mbox{ for }\varepsilon=0\\
= 0 \mbox{ for }\varepsilon= \frac{1}{\rho_M}
\end{array}
\right.
\end{array}
\end{equation}
We see that, if condition (\ref{condad}) is satisfied, $\frac{C(0,\delta)}{A(0,\delta)}<1$ is equivalent with
\[
\begin{array}{l}
0<\frac{\eta_X}{\rho_X}+\alpha-\frac{\beta}{\delta}
- \frac{\rho_M\gamma^2}{\eta_M}-\frac{\sigma_X}{\rho_X}-\frac{\vartheta c_u}{\delta} 
\end{array}
\]
i.e.,
\begin{equation}\label{cond3}
\frac{\beta+\vartheta c_u}{\frac{\eta_X}{\rho_X}+\alpha
- \frac{\rho_M\gamma^2}{\eta_M}-\frac{\sigma_X}{\rho_X}}<\delta,\;
\frac{\eta_X}{\rho_X}+\alpha
- \frac{\rho_M\gamma^2}{\eta_M}-\frac{\sigma_X}{\rho_X}>0
\end{equation}
and we see that this condition is more restrictive than (\ref{condad}).
Also, we notice that under condition (\ref{cond3}), $a$, $b$ and $c$ defined in 
(\ref{abcend}) are positive.
We can conclude, in view of (\ref{acbde}), that for any $\delta$ satisfying (\ref{cond3}),
there exists a unique 
\begin{equation}\label{ba}
\varepsilon_{\delta}\in\left(0,\min(\varepsilon_A,\frac{1}{\rho_M})\right)
\end{equation} 
such that
\begin{equation}\label{rezfin}
\frac{C(\varepsilon_{\delta},\delta)}{A(\varepsilon_{\delta},\delta)}=
\frac{D(\varepsilon_{\delta})}{B}=
\min_{\varepsilon}\max\left(\frac{C(\varepsilon,\delta)}{A(\varepsilon,\delta)},\frac{D(\varepsilon)}{B}
\right)<1
\end{equation}
To find $\delta$ which satisfies (\ref{rezfin}) and the expression of the convergence rate, we divide the proof into three steps.

{\it Step 1. Expression of $\varepsilon_{\delta}$}. 

In view of (\ref{eabcdr}) and (\ref{rezfin}), $\varepsilon_{\delta}$ is a solution of the equation
\begin{equation}\label{ecd}
\begin{array}{l}
f(\varepsilon)=\rho_X^2\frac{3\vartheta^2\sigma_M}{\mu^2}\left(\frac{1}{2}+d_u\right)^2\varepsilon^2 \\
-\left\{\frac{\eta_X}{\rho_X}+\alpha-\frac{\beta}{\delta}
- \frac{\rho_M\gamma^2}{\eta_M} +\rho_X^2\frac{3\vartheta^2\sigma_M}{\mu^2}
\left(\frac{1}{2}+d_u\right)^2\frac{1}{\rho_M} \right.\\ \left.
+\rho_X^2\frac{1}{\rho_M}\frac{3\sigma_M}{\mu^2}\left[\beta+\vartheta\left(\frac{1}{2}+c_u\right)\right]^2\right\}\varepsilon \\

+\left[\frac{\eta_X}{\rho_X}+\alpha-\frac{\beta}{\delta}
- \frac{\rho_M\gamma^2}{\eta_M} -\frac{\sigma_X}{\rho_X}-\frac{\vartheta c_u}{\delta}
\right]\frac{1}{\rho_M}=0 
\end{array}
\end{equation}
and, using the notations of (\ref{abcend}), 
equation (\ref{ecd}) is written as
\[
f(\varepsilon)=a\varepsilon^2-b\varepsilon+c=0
\]
The discriminant of this equation is
\[
\begin{array}{l}
b^2-4ac =\left\{\frac{\eta_X}{\rho_X}+\alpha-\frac{\beta}{\delta}
- \frac{\rho_M\gamma^2}{\eta_M} +\rho_X^2\frac{3\vartheta^2\sigma_M}{\mu^2}
\left(\frac{1}{2}+d_u\right)^2\frac{1}{\rho_M} \right. \\ \left.
+\rho_X^2\frac{1}{\rho_M}\frac{3\sigma_M}{\mu^2}\left[\beta+\vartheta\left(\frac{1}{2}+c_u\right)\right]^2\right\}^2 \\
-4\rho_X^2\frac{3\vartheta^2\sigma_M}{\mu^2}\left(\frac{1}{2}+d_u\right)^2
\left[\frac{\eta_X}{\rho_X}+\alpha-\frac{\beta}{\delta}
- \frac{\rho_M\gamma^2}{\eta_M} -\frac{\sigma_X}{\rho_X}-\frac{\vartheta c_u}{\delta}
\right]\frac{1}{\rho_M} \\ 
=  \left\{\frac{\eta_X}{\rho_X}+\alpha-\frac{\beta}{\delta}
- \frac{\rho_M\gamma^2}{\eta_M} -\rho_X^2\frac{3\vartheta^2\sigma_M}{\mu^2}
\left(\frac{1}{2}+d_u\right)^2\frac{1}{\rho_M} \right. \\ \left.
+\rho_X^2\frac{1}{\rho_M}\frac{3\sigma_M}{\mu^2}\left[\beta+\vartheta\left(\frac{1}{2}+c_u\right)\right]^2\right\}^2 \\
+4\rho_X^2\frac{3\vartheta^2\sigma_M}{\mu^2}\left(\frac{1}{2}+d_u\right)^2\frac{1}{\rho_M}
\left\{\frac{\sigma_X}{\rho_X}+\frac{\vartheta c_u}{\delta}+\rho_X^2\frac{1}{\rho_M}\frac{3\sigma_M}{\mu^2}\left[\beta+\vartheta\left(\frac{1}{2}+c_u\right)\right]^2
\right\}>0
\end{array}
\]
Therefore, since, in view of (\ref{cond3}), $a,\;b,\;c>0$,
the equation has two real positive solutions and $\varepsilon_{\delta}$ is one of them.
We have
\[
\begin{array}{l}
f(\frac{1}{\rho_M})
=-\frac{1}{\rho_M}
\left\{\frac{\sigma_X}{\rho_X}+\frac{\vartheta c_u}{\delta}+\rho_X^2\frac{1}{\rho_M}\frac{3\sigma_M}{\mu^2}\left[\beta+\vartheta\left(\frac{1}{2}+c_u\right)\right]^2
\right\}<0
\end{array}
\]
and therefore, $1/\rho_M$ lies between the two solutions. Consequently, in view of 
(\ref{ba}), $\varepsilon_{\delta}$ is the smallest solution, i.e.,
\begin{equation}\label{ed}
\varepsilon_{\delta}=\frac{1}{2a}\left[b-\left(b^2-4ac\right)^{1/2}\right]
\end{equation}
Finally, in view of (\ref{ba}), we get
\begin{equation}\label{dedd}
\begin{array}{l}
\frac{d\varepsilon_{\delta}}{d\delta}=
\frac{1}{4a\left(b^2-4ac\right)^{1/2}}
\left[2\left(b^2-4ac\right)^{1/2}\frac{db}{d\delta}-2b\frac{db}{d\delta}+
4a\frac{dc}{d\delta}\right] \\ 

\frac{1}{2a\left(b^2-4ac\right)^{1/2}}
\left[\left(b^2-4ac\right)^{1/2}\frac{\beta}{\delta^2}-b\frac{\beta}{\delta^2}+
2a\frac{1}{\rho_M}\left(\frac{\beta}{\delta^2}+\frac{\vartheta c_u}{\delta^2}\right)
\right] \\ 

\frac{\frac{\beta}{\delta^2}}{\left(b^2-4ac\right)^{1/2}}
\left[\frac{1}{\rho_M\beta}\left(\beta+\vartheta c_u\right)-\frac{b-\left(b^2-4ac\right)^{1/2}}{2a}\right] \\ 

\frac{\frac{\beta}{\delta^2}}{\left(b^2-4ac\right)^{1/2}}
\left[\frac{1}{\rho_M\beta}\left(\beta+\vartheta c_u\right)-\varepsilon_\delta\right] 
>\frac{\frac{\beta}{\delta^2}}{\left(b^2-4ac\right)^{1/2}}
\left[\frac{1}{\rho_M}-\varepsilon_\delta\right] >0

\end{array}
\end{equation}
Therefore, we get that 
$\frac{d\varepsilon_{\delta}}{d\delta}>0 \mbox{ for any }\delta \mbox{ satisfying } 
(\ref{cond3})$.

{\it Step 2. Choice of $\hat\delta$ that satisfies 
$E(\varepsilon_{\hat\delta},\hat\delta)\ge 0$.}

For the writing simplicity, let us denote
\begin{equation}\label{cccb}
\begin{array}{l}
b_c=\frac{\eta_X}{\rho_X}+\alpha
- \frac{\rho_M\gamma^2}{\eta_M} 
+\rho_X^2\frac{3\vartheta^2\sigma_M}{\mu^2}
\left(\frac{1}{2}+d_u\right)^2\frac{1}{\rho_M} \\ 
+\rho_X^2\frac{1}{\rho_M}\frac{3\sigma_M}{\mu^2}\left[\beta+\vartheta\left(\frac{1}{2}
+c_u\right)\right]^2 \\
c_c=\left[
\frac{\eta_X}{\rho_X}+\alpha
- \frac{\rho_M\gamma^2}{\eta_M} -\frac{\sigma_X}{\rho_X}
\right]
\frac{1}{\rho_M}
\end{array}
\end{equation}
In view of (\ref{cond3}), $b_c$ and $c_c$ are positive and, 
in view of (\ref{abcend}), we have
\begin{equation}\label{bccc}
b=b_c-\frac{\beta}{\delta} \mbox{ and }c=c_c-\frac{1}{\delta}\frac{\beta+\vartheta c_u}{\rho_M}
\end{equation}
With these notations, condition (\ref{cond3}) reads,
\begin{equation}\label{cond3end}
\frac{\beta+\vartheta c_u}{\rho_Mc_c}<\delta
\end{equation}
Denoting
\begin{equation}\label{ee}
\begin{array}{l}
\varepsilon_E=\frac{\frac{\eta_X}{\rho_X}{-\delta(\beta+\vartheta c_u)}}
{3\frac{\sigma_X\sigma_M}{\mu^2}}, 
\end{array}
\end{equation}
in view of (\ref{eabcdr}), condition $E(\varepsilon_\delta,\delta)\ge 0$ is equivalent with
\begin{equation}\label{condee}
0<\varepsilon_\delta\le \varepsilon_E
\end{equation}
and
\begin{equation}\label{condeg}
0<\delta<\frac{\frac{\eta_X}{\rho_X}}{\beta+\vartheta c_u}
\end{equation}

Now, replacing $\varepsilon_\delta$ given in (\ref{ed}) in equation (\ref{condee}), we get
\begin{equation}\label{b2a}
\begin{array}{l}
b-2a\varepsilon_E\le\left(b^2-4ac\right)^{1/2}
\end{array}
\end{equation}
and we are looking for $\delta$ which satisfies this equation under the conditions (\ref{cond3end}) and (\ref{condeg}), i.e.,
\begin{equation}\label{dint}
\delta\in\left(\frac{\beta+\vartheta c_u}{\rho_Mc_c},\frac{\frac{\eta_X}{\rho_X}}{\beta+\vartheta c_u}\right)
\end{equation}
which can also be written as (\ref{dsend}).
In view of (\ref{ecuend2}) and (\ref{bccc}), $\frac{\beta+\vartheta c_u}{\rho_Mc_c}
<\frac{\frac{\eta_X}{\rho_X}}{\beta+\vartheta c_u}$.
If there are several $\delta$ that satisfy (\ref{b2a}) and (\ref{dint}),
we are looking for the $\delta$ for which 
$\frac{C(\varepsilon_{\delta},\delta)}{A(\varepsilon_{\delta},\delta)}=
\frac{D(\varepsilon_{\delta})}{B}$, defined in (\ref{rezfin}), is as small as possible.
Since $\frac{D(\varepsilon_{\delta})}{B}$ decreases as a function of $\varepsilon_{\delta}$ and the latter is an increasing function of $\delta$,
\begin{equation}\label{chose} 
\begin{array}{l}
\mbox{We choose the maximum }\delta  \mbox{ that satisfies (\ref{b2a}) and (\ref{dint}).}
\end{array}
\end{equation}

1) First, we look for $\delta$ that satisfies
\begin{equation}\label{case1}
b-2a\varepsilon_E\le 0
\end{equation}
Obviously, (\ref{b2a}) holds for $\delta$ satisfying (\ref{case1}).
With notations of (\ref{bccc}) and (\ref{ee}), the above equation can be written as
\begin{equation}\label{ecuat}
2a\frac{\beta+\vartheta c_u}
{3\frac{\sigma_X\sigma_M}{\mu^2}}\delta^2 +\left[b_c-
2a\frac{\frac{\eta_X}{\rho_X}}{3\frac{\sigma_X\sigma_M}{\mu^2}}
\right]\delta -\beta\le 0
\end{equation}
and, in view the sign of its coefficients, it has one positive root, $\delta_+$, and another one, $\delta_-$, is negative.

Since $b>0$ for $\delta$ satisfying (\ref{cond3}) and this condition is equivalent with 
(\ref{cond3end}), it follows that 
the value of $b=b_c-\frac{\beta}{\delta}$ for $\delta=\frac{\frac{\eta_X}{\rho_X}}{\beta+\vartheta c_u}$ is positive. By taking $\delta=\frac{\frac{\eta_X}{\rho_X}}{\beta+\vartheta c_u}$ in (\ref{ecuat}), we get
\[
\begin{array}{l}
2a\frac{\beta+\vartheta c_u}
{3\frac{\sigma_X\sigma_M}{\mu^2}}\left(\frac{\frac{\eta_X}{\rho_X}}{\beta+\vartheta c_u}\right)^2 +\left(b_c-
2a\frac{\frac{\eta_X}{\rho_X}}{3\frac{\sigma_X\sigma_M}{\mu^2}}
\right)\frac{\frac{\eta_X}{\rho_X}}{\beta+\vartheta c_u} -\beta \\
=b_c\frac{\frac{\eta_X}{\rho_X}}{\beta+\vartheta c_u} -\beta

=\frac{\frac{\eta_X}{\rho_X}}{\beta+\vartheta c_u}\left(b_c-\frac{\beta}{\frac{\frac{\eta_X}{\rho_X}}{\beta+\vartheta c_u}}\right)
> 0
\end{array}
\]
and consequently, $\delta_+<\frac{\frac{\eta_X}{\rho_X}}{{\beta+\vartheta c_u}}$. 

If $\frac{\beta+\vartheta c_u}{\rho_Mc_c}\le \delta_+$, then any $\frac{\beta+\vartheta c_u}{\rho_Mc_c}\le \delta\le \delta_+$ satisfies (\ref{dint}) and  (\ref{case1}) and, according with the above remark (\ref{chose}), we chose $\delta_{\rm max1}=\delta_+$, i.e.,
\begin{equation}\label{dss}
\begin{array}{l}
\delta_{\rm max1}=\left\{-\left(b_c-2a\frac{\frac{\eta_X}{\rho_X}}{3\frac{\sigma_X\sigma_M}
{\mu^2}}\right)+\left[\left(b_c-2a\frac{\frac{\eta_X}{\rho_X}}{3\frac{\sigma_X\sigma_M}{\mu^2}}\right)^2 \right.\right. \\ \left.\left.+
8a\frac{\beta+\vartheta c_u}{3\frac{\sigma_X\sigma_M}{\mu^2}}\beta
\right]^{1/2}
\right\} /4a\frac{\beta+\vartheta c_u}{3\frac{\sigma_X\sigma_M}{\mu^2}}
\end{array}
\end{equation}

If $\frac{\beta+\vartheta c_u}{\rho_M c_c}> \delta_+$, then there no 
$0\le\delta\le\delta_+$ which satisfy (\ref{dint}) and (\ref{case1}).

2) If
\begin{equation}\label{co2} 
b-2a\varepsilon_E \ge 0 
\end{equation}
then, from the above reasoning and (\ref{condeg}), we look for $\delta$ that satisfies
\begin{equation}\label{pd} 
\delta_+\le \delta<\frac{\frac{\eta_X}{\rho_X}}{\beta+\vartheta c_u}
\end{equation}
In this case, equation (\ref{b2a}) is equivalent with
\[
a\varepsilon_E^2-b\varepsilon_E +c\le 0
\]
and, in view of (\ref{bccc}), it reads as
\[
\begin{array}{l}
g(\delta) =a\varepsilon_E -\left(b_c-\frac{\beta}{\delta}\right) +\left(c_c-
\frac{1}{\delta}\frac{\beta+\vartheta c_u}{\rho_M}
\right)\frac{1}{\varepsilon_E} \le 0
\end{array}
\] 
For a fixed $\delta$, we have
\[
\begin{array}{l}
g(\delta) = 2\left(c_c-\frac{1}{\delta}\frac{\beta+\vartheta c_u}{\rho_M}\right)^{1/2}
a^{1/2}-\left(b_c-\frac{\beta}{\delta}\right) \\ \;\;\;
\mbox{ if for the given }\delta, \mbox{ we have }
\varepsilon_E
=\left(\frac{c_c-\frac{1}{\delta}\frac{\beta+\vartheta c_u}{\rho_M}}{a}\right)^{1/2}
\\
g(\delta) > 2\left(c_c-\frac{1}{\delta}\frac{\beta+\vartheta c_u}{\rho_M}\right)^{1/2}
a^{1/2}-\left(b_c-\frac{\beta+\vartheta c_u}{\delta}\right) \\
\;\;\;\mbox{ if for the given }\delta, \mbox{ we have }
\varepsilon_E
\ne \left(\frac{c_c-\frac{1}{\delta}\frac{\beta+\vartheta c_u}{\rho_M}}{a}\right)^{1/2}
\end{array}
\] 
Consequently, if for the solution $\delta$ of the equation
\begin{equation}\label{coo4}
\varepsilon_E
=\left(\frac{c_c-\frac{1}{\delta}\frac{\beta+\vartheta c_u}{\rho_M}}{a}\right)^{1/2}
\end{equation}
we have
\begin{equation}\label{coo3}
2\left(c_c-\frac{1}{\delta}\frac{\beta+\vartheta c_u}{\rho_M}\right)^{1/2}
a^{1/2}-\left(b_c-\frac{\beta}{\delta}\right)\le 0 
\end{equation}
then 
$g(\delta)\le 0$, that is (\ref{b2a}) holds for that $\delta$.

With $\delta$ satisfying 
(\ref{coo4}), conditions (\ref{coo3}) and (\ref{co2}) are equivalent. Indeed, for a given $\delta$, in view of (\ref{bccc}), we have 
\[
\left(\frac{c_c-\frac{1}{\delta}\frac{\beta+\vartheta c_u}{\rho_M}}{a}\right)^{1/2}=
\left(\frac{c}{a}\right)^{1/2}
\] 
and 
\[
2\left(c_c-\frac{1}{\delta}\frac{\beta+\vartheta c_u}{\rho_M}\right)^{1/2}
a^{1/2}
-\left(b_c-\frac{\beta}{\delta}\right)=2(ca)^{1/2}
-b
\]
Also, in view of (\ref{coo4}), we have
\[
2a\varepsilon_E-b=2a\left(\frac{c}{a}\right)^{1/2}-b=
2(ac)^{1/2}-b,
\]
i.e., (\ref{coo3}) and (\ref{co2}) are equivalent.
Since, in the present case, we have assumed that (\ref{co2}) is verified, we conclude that if $\delta$ is a solution of (\ref{coo4}) and satisfies (\ref{dint}) then 
$E(\varepsilon_{\delta},\delta)\ge 0$.

In order to find such a $\delta$, in view of (\ref{ee}), we write equation (\ref{coo4}) as,
\begin{equation}\label{coo5}
\frac{\frac{\eta_X}{\rho_X}{-\delta(\beta+\vartheta c_u)}}
{3\frac{\sigma_X\sigma_M}{\mu^2}}
=\left(\frac{c_c-\frac{1}{\delta}\frac{\beta+\vartheta c_u}{\rho_M}}{a}\right)^{1/2}
\end{equation}
or equation (\ref{coo2}).
We have
\[
\begin{array}{l}
\frac{\frac{\eta_X}{\rho_X}{-\delta(\beta+\vartheta c_u)}}
{3\frac{\sigma_X\sigma_M}{\mu}} \left\{
\begin{array}{ll}
\mbox{ is a decreasing function of }\delta \\
=\frac{\frac{\eta_X}{\rho_X}{-\frac{(\beta+\vartheta c_u)^2}{\rho_M c_c}}}
{3\frac{\sigma_X\sigma_M}{\mu}}\mbox{ for }&\delta=\frac{\beta+\vartheta c_u}{\rho_M c_c} \\
=0\mbox{ for }&\delta=\frac{\frac{\eta_X}{\rho_X}}{\beta+\vartheta c_u}
\end{array}\right. \\
\frac{c_c-\frac{1}{\delta}\frac{\beta+\vartheta c_u}{\rho_M}}{a}\left\{
\begin{array}{ll}
\mbox{ is an increasing function of }\delta \\
=0\mbox{ for }&\delta=\frac{\beta+\vartheta c_u}{\rho_M c_c} \\
=\frac{c_c-(\beta+\vartheta c_u)^2/(\frac{\eta_X}{\rho_X})}{a}\mbox{ for }&\delta=\frac{\frac{\eta_X}{\rho_X}}{\beta+\vartheta c_u}
\end{array}\right.
\end{array}
\]
Therefore, equation (\ref{coo4}) has a unique solution 
\begin{equation}\label{ds}
\begin{array}{l}
\frac{\beta+\vartheta c_u}{\rho_M c_c}
<\delta_{\rm max2}
<\frac{\frac{\eta_X}{\rho_X}}{\beta+\vartheta c_u}
\end{array}
\end{equation}
and, since we are in the case when $\delta$ that satisfies $b-2a\varepsilon_E\ge 0$, we  get that $E(\varepsilon_{\delta_{\rm max2}},\delta_{\rm max2})\ge 0$. Also, when $b-2a\varepsilon_E\ge 0$, in view of (\ref{pd}), we have
$\delta_{\rm max1}\le\delta_+\le \delta_{\rm max2}$, and as we have mentioned in (\ref{chose}),
we chose the greatest $\delta$ that satisfy $E(\varepsilon_{\delta},\delta)\ge 0$,
that is, we chose $\hat\delta= \delta_{\rm max2}$.

{\it Step 3. Convergence rate.}

From the previous steps, it follows that $\hat\delta=\delta_{\rm max2}$ defined in (\ref{ds}) satisfies
\begin{equation}\label{rezfinso}
\begin{array}{l}
\frac{C(\varepsilon_{\hat\delta},\hat\delta)}{A(\varepsilon_{\hat\delta},\hat\delta)}=
\frac{D(\varepsilon_{\hat\delta})}{B} 
=\min_{\varepsilon}\max\left(\frac{C(\varepsilon,\hat\delta)}{A(\varepsilon,\hat\delta)},\frac{D(\varepsilon)}{B}
\right)<1 \\
\mbox{and } 
E(\varepsilon_{\hat\delta},\hat\delta)\ge 0

\end{array}
\end{equation}
and, in view of equation (\ref{eqc}) we get
\begin{equation}\label{eqco}
\begin{array}{l}
A(\varepsilon_{\hat\delta},\hat\delta)||u-u^{n+1}||^2_{X} +B||p^{n+1}-p||_{M_S}^2 \\
\le \frac{C(\varepsilon_{\hat\delta},\hat\delta)}{A(\varepsilon_{\hat\delta},\hat\delta)}
A(\varepsilon_{\hat\delta},\hat\delta)||u-u^{n}||^2_{X}
+\frac{D(\varepsilon)}{B}B||p^{n}-p||_{M_S}^2
\end{array}
\end{equation}
for any $n\ge\hat N$, and therefore,
\begin{equation}\label{eqcof}
\begin{array}{l}
A(\varepsilon_{\hat\delta},\hat\delta)||u-u^{n+1}||^2_{X} +B||p^{n+1}-p||_{M_S}^2 \\
\le \max\left\{\frac{C(\varepsilon_{\hat\delta},\hat\delta)}{A(\varepsilon_{\hat\delta},\hat\delta)},\frac{D(\varepsilon)}{B}
\right\} 
\left(A(\varepsilon_{\hat\delta},\hat\delta)||u-u^{n}||^2_{X}
+B||p^{n}-p||_{M_S}^2\right)
\end{array}
\end{equation}
for any $n\ge\hat N$. Now, the item b) of the statement of the theorem is completed.
\end{proof} 

\end{appendix}

\end{document}